\documentclass[12pt,letterpaper]{amsart}
\usepackage[T1]{fontenc}
\usepackage[utf8]{inputenc}
\usepackage{lmodern}
\usepackage[letterpaper,margin=1in,headheight=14pt,headsep=15pt,footskip=14pt]{geometry}
\usepackage{amssymb,mathtools}
\usepackage{booktabs}
\usepackage{microtype}
\usepackage{hyperref}
\hypersetup{
            colorlinks=true,
            linkcolor=red,
            anchorcolor=blue,
            citecolor=green}

\numberwithin{equation}{section}
\newtheorem{theorem}{Theorem}[section]
\newtheorem{lemma}[theorem]{Lemma}
\newtheorem{proposition}[theorem]{Proposition}
\newtheorem{corollary}[theorem]{Corollary}
\theoremstyle{remark}
\newtheorem{remark}[theorem]{Remark}
\newcommand{\Sym}{\operatorname{Sym}}
\newcommand{\SL}{\operatorname{SL}}
\newcommand{\CM}{\mathrm{CM}}

\newcommand{\Res}{\operatorname*{Res}}
\newcommand{\C}{\mathbf C}
\newcommand{\R}{\mathbf R}
\newcommand{\N}{\mathbf N}
\newcommand{\e}{\mathrm e}
\DeclareMathOperator{\disc}{disc}
\DeclareMathOperator{\tr}{tr}
\DeclareMathOperator{\ord}{ord}
\DeclareMathOperator{\Gal}{Gal}
\DeclareMathOperator{\Fix}{Fix}
\DeclareMathOperator{\AI}{AI}
\DeclareMathOperator{\BC}{BC}
\DeclareMathOperator{\lcm}{lcm}
\newcommand{\Q}{\mathbf Q}
\newcommand{\Z}{\mathbf Z}
\newcommand{\one}{\mathbf 1}
\newcommand{\abs}[1]{\lvert #1\rvert}

\newcommand{\fri}{\mathcal S(x,y)}
\allowdisplaybreaks[1]
\title[Hecke coefficients over friable integers]
{Moments of Symmetric-Power Hecke Coefficients at Polynomial Arguments over Friable Integers}
\author{Nanxiang Wang}
\thanks{N. X. Wang, School of Mathematics and Statistics, Qingdao University, 308 Ningxia Road, Qingdao, Shandong 266071, P. C. China, \href{mailto:wangnanxiang@qdu.edu.cn}{\texttt{wangnanxiang@qdu.edu.cn}}.}
\subjclass[2020]{Primary 11N37\quad Secondary 11N25, 11F30, 11F66}
\keywords{Friable integers, Hecke eigenvalues, symmetric powers, polynomial values,
complex multiplication, Eisenstein series}
\date{}

\begin{document}
\begin{abstract}
\normalsize
Let $Q$ be a nonconstant polynomial in $\mathbb Z[X]$ with $Q(n)>0$
for every positive integer $n$. We study moments of symmetric-power Hecke coefficients at
$Q(n)$ as $n$ runs over the $\Psi(x,y)$ positive integers up to
$x$ with no prime factor exceeding $y$.

For each fixed symmetric power
of a holomorphic newform of weight at least two without complex
multiplication (CM), we evaluate the signed divisor expansion of the
second moment truncated at
$x^{1/2-\varepsilon}$, uniformly for $(\log x)^C\le y\le x$.
This holds for primitive irreducible $Q$ with $Q(0)=\pm1$ and
totally real or abelian root field, and for every fixed positive
integer shift $Q(X)=X+h$. For shifts the cutoff reaches $x^{5/8-\varepsilon}$ when
$(\log x)^C\le y\le x^{1/C}$. Cancellation over multiples of
squarefree integers gives an error $O(\Psi(x,y)/\log x)$
at both cutoffs.

For the same forms we obtain full even absolute
moments at $(An+B)^q$ for fixed positive integers $A,B,q$ with
$(A,B)=1$ when $y=x^{1-o(1)}$. We also give upper bounds with
explicit logarithmic exponents and a root-field criterion for CM forms. For
primitive Eisenstein series of weight at least
three we obtain full mixed moments of positive real orders and
determine exactly when the main term vanishes.
\end{abstract}
\maketitle

% List the main sections and the references only.
\setcounter{tocdepth}{1}
\pdfbookmark[1]{Contents}{contents}
\tableofcontents
\clearpage

\section{Introduction and main results}\label{sec:introduction}

\subsection{Background}
Let $\N=\{1,2,\ldots\}$ and let $P^+(n)$ be the largest prime factor
of $n$, with $P^+(1)=1$. For $x\ge y\ge2$ write
\[
 \fri=\{n\in\N:n\le x,\ P^+(n)\le y\},\qquad
 \Psi(x,y)=\#\fri,\qquad u=\frac{\log x}{\log y}.
\]
We use the same counting convention when $0<x<y$, so
$\Psi(x,y)=\lfloor x\rfloor$ in that case. The elements of $\fri$
are the $y$-friable, or $y$-smooth, integers up to $x$.

Even for the shift $n+1$, a friability condition on $n$ leaves
little direct control over the prime divisors of the argument of
a Hecke coefficient. Consider, for example, a non-CM holomorphic cusp
eigenform $f$ of level one and weight
at least two, with normalized Hecke eigenvalues
$\lambda_f(m)$. The Hecke relations give
\[
 \sum_{n\in\fri}|\lambda_f(n+1)|^2
 =\sum_{d\le x+1}\lambda_f(d^2)
       \#\{n\in\fri:n\equiv-1\pmod d\}.
\]
For a modulus $d$ within the range of a distribution theorem, the
natural approximation to the count on the right is
\[
 \frac{1}{\varphi(d)}\#\{n\in\fri:(n,d)=1\},
\]
where $\varphi$ denotes Euler's totient. Replacing the coprimality
condition by a local density introduces a second error. Taking
absolute values before summing over the moduli incurs a loss.
In fact Proposition~\ref{prop:absolute} gives, as $D\to\infty$,
\[
 \sum_{d\le D}\frac{|\lambda_f(d^2)|}{\varphi(d)}
    =(\log D)^{3\sqrt3/(2\pi)+o(1)}.
\]

We first expand the coprimality condition by M\"obius inversion.
For a squarefree divisor $t$ this puts all multiples of $t$ in
the same sum. Here Lemma~\ref{lem:restricted} gives
\[
 \Biggl|\sum_{\substack{d\le D\\t\mid d}}
        \frac{\lambda_f(d^2)}{\varphi(d)}\Biggr|
 \ll \frac{K^{\omega(t)}}{t},
\]
where $K$ is fixed and $\omega(t)$ counts distinct prime factors.
The factor $1/t$ makes the errors in the local densities summable.
Theorem~\ref{th:trunc} and Corollary~\ref{cor:beyond} carry out
this argument for higher symmetric powers and polynomial values.
Section~\ref{sec:cutoff} isolates the remaining large divisors
in the sparse range.

Two settings permit a full evaluation. For powers of affine
polynomials in reduced residue classes and $y=x^{1-o(1)}$,
we start with the unrestricted sum on an arithmetic progression
and bound the contribution from integers having a prime factor
greater than $y$ (Section~\ref{sec:dense}). For Eisenstein series,
a normalization by a power of the argument gives an absolutely
summable divisor expansion. In that case fixed moduli suffice,
even for products of coefficients at different polynomials
(Section~\ref{sec:eis}).

The distribution of friable integers goes back to Dickman and
de Bruijn \cite{Dickman,deBruijn}. We use the estimates of
Hildebrand and the saddle-point theory of Hildebrand and Tenenbaum
\cite{Hildebrand,HildebrandTenenbaum,HT}. Work of Soundararajan,
Harper and Drappeau \cite{Soundararajan,Harper,Drap} supplies the
background on arithmetic progressions. For a fixed shift we use
Pascadi's results \cite{Pascadi,PascadiNew} beyond the square-root
range. Gorodetsky's local estimate \cite{Gorodetsky} controls the
effect of divisibility by a small integer.

Chiriac and Yang \cite{CY} and Woo \cite{Woo} study absolute Hecke
coefficients along polynomial sequences without a friability
restriction. Write $\lambda_j$ for the coefficients of the $j$th
symmetric power. In the monomial problem of \cite{Wang}, the map
$n\mapsto\lambda_j(n^q)$ is multiplicative for all positive integers
$j,q$. For a fixed positive shift $h$ one must test divisibility of
$n+h$ while retaining the restriction on $n$. For a general polynomial
we must count its roots modulo prime powers. These counts enter both the upper
bounds of Theorem~\ref{th:rankin} and the local densities in
Theorem~\ref{th:trunc}. The character calculations below use the same connection between tensor
multiplicities and poles of $L$-functions that occurs in work of
Yang \cite{JYang} on number fields. We use the sieve of Nair and
Tenenbaum \cite{Nair1992,NairTenenbaum} in the form of Henriot
\cite{Henriot,HenriotErr}, and symmetric-power functoriality and
base change as in \cite{NT,CNT}.

\subsection{Notation and local factors}
All logarithms are natural. The letter $p$ denotes a prime and
$\one_{\mathcal A}$ is $1$ if the assertion $\mathcal A$ holds
and $0$ otherwise. We denote by $\varphi,\mu,\tau$ and
$\omega$ the Euler totient, the M\"obius function, the divisor
function and the number of distinct prime factors, respectively.
We write $p^\nu\Vert m$ if $p^\nu\mid m$ and $p^{\nu+1}\nmid m$.
The Dirichlet convolution is
$(a*b)(m)=\sum_{d\mid m}a(d)b(m/d)$.
We use $\zeta(s)=\sum_{m\ge1}m^{-s}$ for $\Re s>1$ and its
meromorphic continuation. For $R\in\Z[X]$ put
\[
 \rho_R(m)=\#\{b\bmod m:R(b)\equiv0\pmod m\}.
\]
Throughout, the sampling polynomial $Q\in\Z[X]$ is nonconstant,
has positive leading coefficient and satisfies $Q(n)>0$ for every
$n\in\N$. All forms and polynomials are fixed unless indicated
otherwise. Constants in $O$ and $\ll$ may depend on the fixed
data and fixed auxiliary parameters. All limits in $x$ concern
$x\to\infty$.

Let $f(z)=\sum_{m\ge1}a_f(m)e^{2\pi imz}$ be a holomorphic cuspidal
newform of weight $k\ge1$, level $N$ and nebentypus $\chi$, normalized
by $a_f(1)=1$. Write $\lambda_f(m)=a_f(m)m^{-(k-1)/2}$. We say that
$f$ has complex multiplication (CM) by an imaginary quadratic field
$K$ if its automorphic representation is induced from a Hecke
character of $K$. Otherwise we call $f$ non-CM.

For a prime $p$, let $I_p$ be the inertia subgroup of the local Weil
group and $(r_p,N_p)$ the Weil--Deligne parameter of $f$ on
$V_p=\C^2$ in unitary normalization. For $j\ge1$ put
$V_{p,j}=\Sym^j V_p$ and $r_p^{(j)}=\Sym^j r_p$. The induced nilpotent
operator on $V_{p,j}$ is given by
\[
 N_p^{(j)}(v_1\cdots v_j)=
 \sum_{a=1}^j v_1\cdots N_p(v_a)\cdots v_j .
\]
Let $U_{p,j}=(\ker N_p^{(j)})^{I_p}$ be the subspace killed by
$N_p^{(j)}$ and fixed by inertia. A geometric Frobenius lift
$\mathrm{Fr}_p$ acts on $U_{p,j}$. We define the multiplicative
coefficients $\lambda_j=\lambda_{\Sym^j f}$ at every prime by
\begin{equation}\label{eq:localWD}
 \sum_{\nu\ge0}\lambda_j(p^\nu)T^\nu
  =\det\!\left(1-T\,r_p^{(j)}(\mathrm{Fr}_p)
                         \big|_{U_{p,j}}\right)^{-1}.
\end{equation}
Here the determinant is taken on the indicated invariant subspace.
Setting $T=p^{-s}$ gives the standard local Euler factor. In weight
one we use the finite-image representation $\rho_f$ of Deligne
and Serre \cite[Theorems~4.1 and~4.6(b)]{DS}, with zero monodromy and with the dual taken
if the representation is normalized using arithmetic Frobenius.
At $p\nmid N$ write
$\alpha_p+\beta_p=\lambda_f(p)$, $\alpha_p\beta_p=\chi(p)$, with
$|\alpha_p|=|\beta_p|=1$. In this case the right side of
\eqref{eq:localWD} equals
\[
 \prod_{a=0}^j(1-\alpha_p^{j-a}\beta_p^aT)^{-1}.
\]
In particular $\lambda_1=\lambda_f$. For $j,r\in\N$ put
\begin{equation}\label{eq:S}
 S_{j,r}(x,y;Q,f)=\sum_{n\in\fri}|\lambda_j(Q(n))|^{2r}.
\end{equation}
For trivial nebentypus the coefficients are real. In general the
triangle inequality gives
$\big|\sum_{n\in\fri}\lambda_j(Q(n))^{2r}\big|\le S_{j,r}(x,y;Q,f)$.

\subsection{Upper bounds}

\begin{theorem}\label{th:upper}
Let $f$ have weight $k\ge1$ and suppose that $Q(0)\ne0$.
For fixed $j,r\ge1$ there exist $C_0,C_1>0$ such that, uniformly
for $(\log x)^{C_0}\le y\le x$,
\begin{equation}\label{eq:upper}
 S_{j,r}(x,y;Q,f)\ll\Psi(x,y)(\log x)^{C_1}.
\end{equation}
\end{theorem}
At $y=\exp\{(\log\log x)^2\}$ the right side of \eqref{eq:upper}
is $o(x(\log x)^{-M})$ for each fixed $M>0$ by \eqref{eq:dickman}.
A second estimate makes the logarithmic exponents explicit and
also allows $Q(0)=0$.

Factor $Q$ as
\begin{equation}\label{eq:factor}
 Q(X)=c_Q X^a\prod_{i=1}^{s}R_i(X)^{e_i},
\end{equation}
where $c_Q$ is the positive content, $a\ge0$, $e_i\ge1$ and the
$R_i$ are distinct primitive irreducible polynomials with positive
leading coefficients and $R_i(0)\ne0$. The empty product is one.
For a root $\theta_i$ of $R_i$ put $F_i=\Q(\theta_i)$ and write
$\rho_i=\rho_{R_i}$. For $e\ge0$ put
\begin{equation}\label{eq:H}
 W_{j,e}=\Sym^e(\Sym^j\C^2),\qquad
 H_{j,e}(z)=\sum_{\substack{a_0+\cdots+a_j=e\\a_i\ge0}}
                 z^{je-2\sum_{i=0}^j ia_i}.
\end{equation}
The character of $W_{j,e}$ on $\operatorname{diag}(z,z^{-1})$
is $H_{j,e}(z)$. With $[z^m]$ denoting Laurent coefficient extraction,
define
\begin{equation}\label{eq:kappa}
 \kappa_e=[z^0]H_{j,e}(z)^{2r}-[z^2]H_{j,e}(z)^{2r}.
\end{equation}
In the CM case write $\mathrm i=\sqrt{-1}$ and put
\begin{equation}\label{eq:cmindices}
\begin{aligned}
 A_e&=[z^0]H_{j,e}(z)^{2r}, & B_e&=H_{j,e}(\mathrm i)^{2r},\\
 \kappa_e^{\CM}&=\tfrac12(A_e+B_e),&
 \kappa'_e&=\tfrac12(A_e-B_e).
\end{aligned}
\end{equation}
In particular $\kappa_0=\kappa_0^{\CM}=1$.

\begin{theorem}\label{th:rankin}
Let $k\ge2$ and $j,r\ge1$ be fixed. In each of the following
cases, for every fixed $B>0$ there exists $y_0$ such that,
uniformly for $y_0\le y\le x$,
\begin{equation}\label{eq:rankin}
 S_{j,r}(x,y;Q,f)\ll
 x(\log x)^\beta(\log y)^{\varkappa-1}\frac{e^{-Bu}}{u}.
\end{equation}
\begin{enumerate}
\item If $f$ is non-CM and each $F_i$ is totally real or abelian
over $\Q$, the exponents are given by
\[
 \varkappa=\kappa_a,\qquad \beta=\sum_{i=1}^{s}(\kappa_{e_i}-1).
\]
\item If $f$ has CM by $K$, the fields $F_i$ are arbitrary and
\[
 \varkappa=\kappa_a^{\CM},\qquad
 \beta=\sum_{i=1}^{s}
   \bigl(\kappa_{e_i}^{\CM}-1+\one_{K\subseteq F_i}\kappa_{e_i}'\bigr).
\]
\end{enumerate}
\end{theorem}
The CM exponent depends on whether the individual root field
contains $K$. Containment in the splitting field alone is
insufficient. For instance, $X^3+2$ is irreducible by Eisenstein's
criterion at $2$. Its splitting field contains the cube roots of
unity, whereas its cubic root field cannot contain the quadratic
field $\Q(\sqrt{-3})$. For CM by this field the extra term vanishes.

The estimate allows fixed prime divisors of $XQ(X)$.
The weight-one version is given in Corollary~\ref{cor:weightone}.
For fixed $B$ the factor $e^{-Bu}$ decays more slowly than the
Dickman function as $u\to\infty$.

\subsection{Truncated second moments}
Put $g_j(m)=|\lambda_j(m)|^2$ and $h_j=\mu*g_j$. Thus
$g_j(m)=\sum_{d\mid m}h_j(d)$. For a real parameter $D\ge1$ put
\begin{equation}\label{eq:trdef}
 T_{j,f,Q}(x,y;D)=
 \sum_{n\in\fri}\ \sum_{\substack{d\mid Q(n)\\d\le D}}h_j(d).
\end{equation}
Since $h_j(p)=|\lambda_j(p)|^2-1$ can be negative, the truncation
in \eqref{eq:trdef} gives no general lower bound for
$S_{j,1}(x,y;Q,f)$. The cutoff applies to the divisor $d$, while
$n$ ranges over the entire set $\fri$.

The saddle point $\alpha=\alpha(x,y)$ is the unique positive solution of
\begin{equation}\label{eq:alpha}
 \sum_{p\le y}\frac{\log p}{p^\alpha-1}=\log x.
\end{equation}
The left side decreases continuously from infinity to zero. By
\cite[(3.3) and the preceding paragraph]{DrapShao}, for a sufficiently
large absolute $C$ and $(\log x)^C\le y\le x$ we have
\begin{equation}\label{eq:alpharange}
 \tfrac34\le\alpha<1,\qquad
 1-\alpha\ll\frac{\log(u+1)}{\log y}
\end{equation}
for all sufficiently large $x$.

Write $\Z_p$ for the ring of $p$-adic integers, $\Z_p^\times$ for its
units and $\ord_p$ for the valuation, with $\ord_p(0)=+\infty$.
For $3/4\le v\le1$ let $\mu_{p,v}$ be the probability measure on
$\Z_p$ giving zero mass to $0$ and satisfying
\begin{equation}\label{eq:mupv}
 \mu_{p,v}(p^\nu\Z_p^\times)=(1-p^{-v})p^{-v\nu}\quad(\nu\ge0).
\end{equation}
Conditional on the valuation, the unit part has normalized Haar
measure on $\Z_p^\times$. For $m\in\N$ we also write $\mu_{m,v}$
for the product, under the Chinese remainder isomorphism, of the
images of $\mu_{p,v}$ on $\Z/p^a\Z$ for $p^a\Vert m$.
For a class $b\bmod m$, the notation $\mu_{m,v}(b)$ always refers
to this finite measure. In particular a unit class modulo $p^\nu$
has probability $(1-p^{-v})/\varphi(p^\nu)$ for $\nu\ge1$.

For the forms and polynomials of Theorem~\ref{th:trunc} below, put
\begin{align}
 \Delta_{p,Q,v}(\nu)
  &=\mu_{p,v}\{t\in\Z_p:p^\nu\mid Q(t)\},\qquad \nu\ge0,
        \label{eq:DeltaQ}\\
 \mathcal C_{j,f,Q}(v)&=\prod_p\left(1+\sum_{\nu\ge1}h_j(p^\nu)
                    \Delta_{p,Q,v}(\nu)\right).\label{eq:const}
\end{align}
The product is taken in increasing order of the primes. If
$Q(0)=\pm1$, all roots modulo $p^\nu$ are units for $\nu\ge1$, so
\begin{equation}\label{eq:unitclass}
 \Delta_{p,Q,v}(\nu)=
 \frac{1-p^{-v}}{1-p^{-1}}\frac{\rho_Q(p^\nu)}{p^\nu}\qquad(\nu\ge1).
\end{equation}
For $Q(X)=X+h$ with fixed $h\in\N$, write $s_p=\ord_p(h)$. In this case
\begin{equation}\label{eq:shiftclass}
 \Delta_{p,Q,v}(\nu)=
 \begin{cases}
 p^{-v\nu},&0\le\nu\le s_p,\\
 (1-p^{-v})p^{-vs_p}/\varphi(p^{\nu-s_p}),&\nu>s_p.
 \end{cases}
\end{equation}
Indeed the congruence fixes the valuation at $s_p$ when $\nu>s_p$.
The two formulas agree for $Q=X+1$. At $v=1$ the measure $\mu_{p,1}$
is additive Haar measure, so in both cases
$\Delta_{p,Q,1}(\nu)=\rho_Q(p^\nu)/p^\nu$.

\begin{theorem}\label{th:trunc}
Let $f$ be non-CM of weight $k\ge2$, with arbitrary level and
nebentypus, and fix $j\ge1$. Suppose that either
\begin{enumerate}
\item $Q$ is primitive and irreducible, $Q(0)=\pm1$, and its root
field is totally real or abelian over $\Q$, or
\item $Q(X)=X+h$ for a fixed positive integer $h$.
\end{enumerate}
For each $0<\varepsilon<1/2$ there are $C,\delta>0$ such that
\begin{equation}\label{eq:trunc}
 T_{j,f,Q}(x,y;D)=
 \Psi(x,y)\left\{\mathcal C_{j,f,Q}(\alpha)+
 O\!\left(\frac1{\log x}+D^{-\delta}\right)\right\}
\end{equation}
uniformly for
\[
 (\log x)^C\le y\le x,\qquad 1\le D\le x^{1/2-\varepsilon}.
\]
The product \eqref{eq:const} converges uniformly for $3/4\le v\le1$,
is positive and bounded away from zero there, and is Lipschitz continuous.
For $Q(X)=X+h$ its value at $v=1$ is independent of $h$ and equals
\begin{equation}\label{eq:shiftres}
 \mathcal C_{j,f,Q}(1)=\Res_{s=1}\sum_{m\ge1}\frac{|\lambda_j(m)|^2}{m^s}.
\end{equation}
\end{theorem}

\begin{corollary}\label{cor:beyond}
Under the hypotheses on $f,j,Q$ in Theorem~\ref{th:trunc} with $Q(X)=X+h$,
let $0<\varepsilon<5/8$. There are $C,\delta>0$ such that
\eqref{eq:trunc} holds uniformly for
\[
 (\log x)^C\le y\le x^{1/C},\qquad 1\le D\le x^{5/8-\varepsilon}.
\]
\end{corollary}
The exponent $5/8$ follows from Pascadi's preprint
\cite[Theorem~1.5]{PascadiNew}.
His published theorem \cite[Theorem~1.1]{Pascadi} gives
$66/107$ in its place, with $0<\varepsilon<66/107$.

In each range the estimate is an asymptotic whenever $D\to\infty$.
For any fixed admissible $\theta>0$, taking $D=x^\theta$ gives
error $O(\Psi(x,y)/\log x)$. At $y=\exp\{(\log\log x)^2\}$,
\eqref{eq:alpharange} and Lipschitz continuity give
\[
 T_{j,f,Q}(x,y;x^\theta)=\Psi(x,y)
 \left\{\mathcal C_{j,f,Q}(1)+O\!\left(\frac1{\log\log x}\right)\right\}.
\]
To deduce the same asymptotic for the full second moment in this
range one would need cancellation in the sum over $d>x^\theta$.
We return to this question in Section~\ref{sec:cutoff}.

\subsection{Affine moments in the dense range}
For positive integers $q,j,r,A$, put
\[
 G_{q,j,r}(m)=\abs{\lambda_j(m^q)}^{2r},\qquad
 D_A(s)=\sum_{\substack{m\ge1\\(m,A)=1}}
          \frac{G_{q,j,r}(m)}{m^s}\quad(\Re s>1).
\]
We use $\kappa_q$ from \eqref{eq:kappa} with $e=q$.

\begin{theorem}\label{th:dense}
Let $f$ be non-CM of weight $k\ge2$. Fix positive integers
$A,B,q,j,r$ with $(A,B)=1$. There are a real polynomial $\mathcal P_A$
of degree $\kappa_q-1$ and a constant $\delta>0$ such that, uniformly
for $\sqrt x\le y\le x$,
\begin{equation}\label{eq:densequantitative}
 \begin{aligned}
 \sum_{n\in\fri}G_{q,j,r}(An+B)
 &=x\mathcal P_A(\log x)\\
 &\quad+O\!\left(x^{1-\delta}
      +x(\log x)^{\kappa_q-2}\log(x/y)\right).
 \end{aligned}
\end{equation}
The polynomial is independent of $B$ and is given by
\begin{equation}\label{eq:densepolynomial}
 \mathcal P_A(t)=\frac1{\varphi(A)}\Res_{s=1}
 \left\{\frac{A^s e^{(s-1)t}}{s}D_A(s)\right\}.
\end{equation}
Its leading coefficient is
\[
 c_A=\frac{A}{\varphi(A)(\kappa_q-1)!}
      \lim_{s\to1^+}(s-1)^{\kappa_q}D_A(s)>0.
\]
In particular, whenever $\log(x/y)=o(\log x)$, one has
\begin{equation}\label{eq:dense}
 \sum_{n\in\fri}G_{q,j,r}(An+B)\sim c_Ax(\log x)^{\kappa_q-1}.
\end{equation}
\end{theorem}

At $y=x$ the error in \eqref{eq:densequantitative} is $O(x^{1-\delta})$.
For $y=x^\theta$ with fixed $1/2\le\theta<1$, the second term in the
error bound has the same order as the leading term.

\begin{remark}[The ordinary second moment]\label{rem:denseordinary}
Take $j=q=r=1$, so that $\kappa_q=1$. Write
$\operatorname{Ad}f=\Sym^2 f\otimes\chi^{-1}$, and put
\[
 R_p(s)=\sum_{\nu\ge0}\abs{\lambda_f(p^\nu)}^2p^{-\nu s},
 \qquad
 H_N(s)=\prod_{p\mid N}
 \frac{R_p(s)}{(1+p^{-s})L_p(s,\operatorname{Ad}f)}.
\]
For $p\nmid N$, the Hecke relations give, with $z=p^{-s}$,
\[
 R_p(s)=
 \frac{1+z}{(1-z)(1-\alpha_p\overline{\beta_p}z)
                     (1-\beta_p\overline{\alpha_p}z)}
 =(1+z)L_p(s,\operatorname{Ad}f).
\]
Multiplying the local identities gives, for $\Re s>1$,
\[
 D_A(s)=\frac{\zeta(s)L(s,\operatorname{Ad}f)}{\zeta(2s)}
 H_N(s)\prod_{p\mid A}R_p(s)^{-1}.
\]
Thus
\[
 c_A=\frac{A}{\varphi(A)}
 \frac{L(1,\operatorname{Ad}f)}{\zeta(2)}
 H_N(1)\prod_{p\mid A}R_p(1)^{-1}.
\]
If $p$ divides both $A$ and $N$, the factor $R_p(s)^{-1}$ removes
the local series restored by $H_N(s)$. For squarefree $N$ and trivial
nebentypus, the local representation at each $p\mid N$ is an
unramified twist of the Steinberg representation. Hence
\[
 R_p(s)=L_p(s,\operatorname{Ad}f)=(1-p^{-s-1})^{-1}
 \quad(p\mid N),\qquad
 H_N(s)=\prod_{p\mid N}(1+p^{-s})^{-1},
\]
in agreement with \cite[(3.5)]{ChoieKohnen}. At level one, $H_1(s)=1$
and $c_1=L(1,\Sym^2 f)/\zeta(2)$.
\end{remark}

\subsection{Full Eisenstein moments}
Fix an integer $k\ge3$ and primitive Dirichlet characters $\chi_1,\chi_2$
of conductors $f_1,f_2$ satisfying $\chi_1(-1)\chi_2(-1)=(-1)^k$.
Put $\kappa=k-1$. We use the generalized Bernoulli numbers given by
\[
 \sum_{a=1}^{f_2}\chi_2(a)\frac{t e^{at}}{e^{f_2t}-1}
   =\sum_{m\ge0}B_{m,\chi_2}\frac{t^m}{m!}.
\]
For the character of conductor one these agree with the ordinary
Bernoulli numbers defined by $t/(e^t-1)=\sum_{m\ge0}B_mt^m/m!$,
except that $B_{1,1}=1/2$. Set $c_0=0$ if $f_1>1$ and
$c_0=-B_{k,\chi_2}/(2k)$ if $f_1=1$. The normalized primitive
Eisenstein series attached to this pair is
\begin{equation}\label{eq:eis-explicit-form-new}
 E(z)=c_0+\sum_{n\ge1}a_E(n)e^{2\pi inz},\qquad
 a_E(n)=\sum_{d\mid n}\chi_1(n/d)\chi_2(d)d^\kappa.
\end{equation}
For a Dirichlet character $\omega$ modulo $M$, write
$M_k(\Gamma_0(M),\omega)$ for the space of holomorphic modular forms
of weight $k$ and character $\omega$ on
$\Gamma_0(M)=\{\left(\begin{smallmatrix}a&b\\c&d\end{smallmatrix}\right)
\in\SL_2(\Z):M\mid c\}$.
By \cite[Theorems~5.8--5.10]{Stein}, $E$ belongs to
$M_k(\Gamma_0(f_1f_2),\chi_1\chi_2)$ and is a simultaneous eigenform
for the Hecke operators, with $a_E(1)=1$. At level one we write
\[
 E_k^\circ(z)=-\frac{B_k}{2k}
   +\sum_{n\ge1}\sigma_{\kappa}(n)e^{2\pi inz},\qquad
 \sigma_a(n)=\sum_{d\mid n}d^a\quad(a\in\R).
\]

Fix an integer $j\ge1$. For $0\le a\le j$, let $\vartheta_a$ be
the primitive character inducing $\chi_1^a\chi_2^{j-a}$ on the units
modulo $\lcm(f_1,f_2)$, and let $F_a$ be its conductor.
We extend each $\vartheta_a$ by zero off the units modulo $F_a$.
Writing $L(s,\vartheta)=\sum_{n\ge1}\vartheta(n)n^{-s}$ for $\Re s>1$,
we define the multiplicative coefficients $\lambda_{E,j}$ by
\begin{equation}\label{eq:eis-sym-dirichlet-new}
 L_{E,j}(s)=\prod_{a=0}^{j}L\bigl(s+(a-j/2)\kappa,\vartheta_a\bigr)
   =\sum_{n\ge1}\frac{\lambda_{E,j}(n)}{n^s}
 \qquad(\Re s>1+j\kappa/2).
\end{equation}
This is the standard $L$-function of the $j$th symmetric power of the
reducible parameter of $E$. In particular, the convolution in
\eqref{eq:eis-explicit-form-new} gives
$\lambda_{E,1}(n)=a_E(n)n^{-\kappa/2}$.

For each prime $p$, set
\[
 \mathcal I_p=\{0\le a\le j:p\nmid F_a\},\qquad
 \eta_{a,p}=\vartheta_a(p)p^{-a\kappa}\quad(a\in\mathcal I_p).
\]
The normalized prime-power coefficients satisfy
\begin{equation}\label{eq:eis-normalized-local-new}
 c_{p,\nu}=p^{-\nu j\kappa/2}\lambda_{E,j}(p^\nu),\qquad
 \sum_{\nu\ge0}c_{p,\nu}T^\nu
    =\prod_{a\in\mathcal I_p}(1-\eta_{a,p}T)^{-1}.
\end{equation}
Thus $c_{p,\nu}$ is the sum of
$\prod_{a\in\mathcal I_p}\eta_{a,p}^{m_a}$ over all nonnegative
integers $m_a$ with $\sum_{a\in\mathcal I_p}m_a=\nu$.
An empty product is one. At $p\nmid f_1f_2$ all indices occur and
$\vartheta_a(p)=\chi_1(p)^a\chi_2(p)^{j-a}$. At a ramified prime a
product of characters can become unramified. For example, take
$\chi_1=\chi_2$ equal to the quadratic character of conductor $5$,
$k\ge4$ even and $j=2$. All three inducing characters are trivial, so
\[
 L_{E,2}(s)=\zeta(s-\kappa)\zeta(s)\zeta(s+\kappa),\qquad
 \lambda_{E,2}(5)=5^\kappa+1+5^{-\kappa},
\]
although $a_E(5)=0$.

For a real number $\ell>0$, put
\begin{equation}\label{eq:w}
 c=\frac{j\ell\kappa}{2},\qquad
 w(n)=n^{-c}|\lambda_{E,j}(n)|^\ell.
\end{equation}
Let $Q\in\Z[X]$ be nonconstant and positive on the positive integers,
of degree $d_Q$ and leading coefficient $a_Q>0$. With the measures
of \eqref{eq:mupv}, define
\begin{equation}\label{eq:CE}
 \mathcal E_Q(v)=\prod_p\int_{\Z_p}
 w\bigl(p^{\ord_p Q(t)}\bigr)\,d\mu_{p,v}(t)
 \qquad(3/4\le v\le1).
\end{equation}
Each $\mu_{p,v}$ is nonatomic, so the integrand may be assigned any
value at the finitely many roots of $Q$ in $\Z_p$.

We use the following convention for \eqref{eq:CE} and the mixed
product \eqref{eq:eis-mixed-density}. If $F_p(v)$ denotes the local
factor, absolute and uniform convergence on $[3/4,1]$ means that
\[
 \sum_p\sup_{3/4\le v\le1}|F_p(v)-1|<\infty.
\]
This condition permits a finite number of vanishing local factors.

\begin{theorem}\label{th:eis}
There is an absolute constant $C_0>0$ such that, uniformly for
$(\log x)^{C_0}\le y\le x$,
\begin{equation}\label{eq:eis}
 \sum_{n\in\fri}|\lambda_{E,j}(Q(n))|^\ell
 =a_Q^c x^{d_Qc}\Psi(x,y)
    \left\{\frac{\alpha}{\alpha+d_Qc}\mathcal E_Q(\alpha)+o(1)\right\}.
\end{equation}
The product \eqref{eq:CE} converges absolutely and uniformly on
$[3/4,1]$. It is bounded away from zero there if and only if no
prime $p$ with $\mathcal I_p=\varnothing$ divides every value of $Q$.
If such a prime exists, every summand in \eqref{eq:eis} vanishes.
At level one $\lambda_{E,j}(m)>0$ for every $m\ge1$, so the main
term is positive for every $Q$.
\end{theorem}

The absolute summability of $\mu*w$ allows us to treat several
Eisenstein series and polynomials simultaneously. We prove the
general transfer formula in Theorem~\ref{thm:eis-transfer} and
the mixed moment asymptotic in Theorem~\ref{thm:eis-mixed-new}.

\section{Friable distribution and general upper bounds}\label{sec:upper}
We first record the analytic input on arithmetic progressions. For $m\ge1$ put
\begin{align*}
 \Psi(X,y;b,m)&=\#\{n\in\mathcal S(X,y):n\equiv b\pmod m\},\\
 \Psi_m(X,y)&=\#\{n\in\mathcal S(X,y):(n,m)=1\}.
\end{align*}
Write
\[
 \Delta_m(X,y)=\max_{(b,m)=1}
 \left|\Psi(X,y;b,m)-\frac{\Psi_m(X,y)}{\varphi(m)}\right|.
\]
\begin{lemma}\label{lem:BV}
For any fixed $L,M>0$, there exist $C>0$ and $\eta_0>0$ such that, for $(\log X)^C\le y\le X$,
\begin{equation}\label{eq:BV}
 \sum_{m\le X^{\eta_0}}\tau(m)^L\Delta_m(X,y)\ll_{L,M}\Psi(X,y)(\log X)^{-M}.
\end{equation}
The estimate also holds with the upper bound $X^{1/2-\varepsilon}$ in place
of $X^{\eta_0}$ for every fixed $0<\varepsilon<1/2$, on increasing $C$ in
terms of $\varepsilon,L,M$.
\end{lemma}
\begin{proof}
Apply Drappeau's weighted form \cite[Proposition~1]{Drap} of Harper's
theorem \cite{Harper} with weight $\tau(m)^L$ and with his parameters
$\vartheta=1/2$ and $A=M$. This weight is submultiplicative and
$\tau(m)^L\ll_{L,\xi}m^\xi$ for each $\xi>0$. Also, for $z\ge 2$,
\[
 \sum_{m\le z}\tau(m)^L
 \le z\prod_{p\le z}\left(1+\sum_{\nu\ge1}
                    \frac{(\nu+1)^L}{p^\nu}\right)
 \ll_L z(\log z)^{2^L},
\]
since the local factor is $1+2^L/p+O_L(p^{-2})$.

For clarity, the lower bound needed to apply the proposition follows
by counting products of distinct primes. With $C>1$ fixed, put
$Y=(\log X)^C$, $\ell=\lfloor\log X/\log Y\rfloor$, and let $\pi(Y)$
count the primes up to $Y$. For $y\ge Y$ the prime number theorem gives
\[
 \Psi(X,y)\ge\binom{\pi(Y)}{\ell}
 \ge\left(\frac{\pi(Y)}{\ell}\right)^\ell
 =X^{1-1/C+o(1)}.
\]
In particular, for $C>1/\varepsilon$ and large $X$ we have
$\Psi(X,y)\ge X^{1-\varepsilon}$. Thus
$T=X^{1/2-\varepsilon}$ satisfies the required restriction
$T\le\sqrt{\Psi(X,y)}$.

Write $u_X=\log X/\log y$ and $H(t)=\exp\{t/(\log(t+2))^2\}$.
For some $\delta,\eta>0$ the first error in \cite[Proposition~1]{Drap} is
\[
 \ll\Psi(X,y)\{H(u_X)^{-\delta}(\log X)^{-M}+y^{-\delta}\}.
\]
Take $C$ sufficiently large for that proposition and for $C\delta\ge M$.
For $\eta_0=\min(\eta,1/8)$ and $C>2$, its small-modulus estimate
gives \eqref{eq:BV}. At the cutoff $T$ the additional error is
\[
 \ll(\log X)^6\sqrt{\Psi(X,y)}
 \bigl(T+\sqrt{\Psi(X,y)}X^{-\eta/2}\bigr)
 \max_{m\le T}\tau(m)^L.
\]
Now $T/\sqrt{\Psi(X,y)}\le X^{-\varepsilon/2}$.
Taking $\xi<\min(\eta,\varepsilon)/4$ in the pointwise divisor bound
absorbs this term into $O_{L,M,\varepsilon}(\Psi(X,y)(\log X)^{-M})$.
\end{proof}
For use with fixed polynomials we give two elementary observations.
\begin{lemma}\label{lem:roots}
If $R\in\Z[X]$ is a nonconstant squarefree polynomial (over $\Q$), there
exists $K_R\ge1$ such that $\rho_R(p^\nu)\le K_R$ for every prime $p$ and
$\nu\ge1$. In particular $\rho_R(m)\ll\tau(m)^L$ for a fixed $L$.
\end{lemma}
\begin{proof}
Choose $A,B\in\Z[X]$ with $AR+BR'=c$ for some nonzero integer $c$,
using coprimality over $\Q$. For $p\nmid c$, every root modulo $p$
is simple, so Hensel's lemma gives $\rho_R(p^\nu)\le\deg R$.
For $p\mid c$ put $b=\ord_p c$. If $\nu>2b$, an integer $t$ with
$p^\nu\mid R(t)$ satisfies $\ord_p R'(t)\le b$. The strong form of
Hensel's lemma gives a root in $\Z_p$ congruent to $t$ modulo
$p^{\nu-b}$. There are at most $\deg R$ roots in $\Z_p$, each accounting
for at most $p^b$ classes modulo $p^\nu$. For $\nu\le2b$ the trivial
bound $p^{2b}$ suffices. Only finitely many primes divide $c$.
The Chinese remainder theorem gives the last assertion on taking
$2^L\ge K_R$.
\end{proof}
\begin{lemma}\label{lem:small}
Given $D,J,\delta>0$, there exists $L>0$ such that, uniformly for $1\le m\ll
x^J$ and large $x$,
\begin{equation}\label{eq:small}
 \tau(m)^D\ll\sum_{d\mid m,\ d\le x^\delta}\tau(d)^L.
\end{equation}
\end{lemma}
\begin{proof}
There are $O_{J,\delta}(1)$ prime factors of $m$ exceeding
$x^{\delta/2}$, counted with multiplicity. Their product has bounded
divisor function. Partition the remaining prime factors, with multiplicity,
into successive maximal blocks of product at most $x^\delta$.
Except possibly for the last block, each product exceeds $x^{\delta/2}$.
Hence the block products $d_1,\ldots,d_b$ satisfy $b\le b_0(J,\delta)$
for large $x$. In the absence of any blocks use $b=1$, $d_1=1$.
By submultiplicativity,
\[
 \tau(m)^D\ll_{J,\delta,D}\prod_{i=1}^b\tau(d_i)^D
 \le\max_{1\le i\le b}\tau(d_i)^{Db_0}.
\]
Each $d_i$ occurs in \eqref{eq:small}, proving the claim with $L=Db_0$.
\end{proof}

\begin{proof}[Proof of Theorem~\ref{th:upper}]
For $k\ge2$, Deligne's bound \cite{Deligne} applies at the good primes.
In fact every finite component is tempered in the unitary normalization
by \cite[Theorem~1]{Blasius}. For $k=1$ the Artin
representation has finite image \cite{DS}. If $N_p=0$, the Weil
representation is bounded, as are its symmetric powers. If $N_p\ne0$,
the parameter is a unitary twist of the two-dimensional special
representation. In this case the kernel of $N_p^{(j)}$ is generated
by the $j$th power of a generator of $\ker N_p$. Frobenius acts on this
line with an eigenvalue of modulus $p^{-j/2}$. Taking inertia invariants
either preserves the line or gives the zero space. In all cases the
local generating function has at most $j+1$ reciprocal linear factors
with parameters of modulus at most one. Expanding it gives
\begin{equation}\label{eq:ram}
 \abs{\lambda_j(p^\nu)}\le \binom{\nu+j}{j}\le(\nu+1)^j.
\end{equation}
Indeed a weak composition of $\nu$ into $j+1$ nonnegative parts is determined
by its first $j$ parts. By multiplicativity the summand in \eqref{eq:S}
is at most $\tau(Q(n))^{2jr}$.

Write $Q=c\prod_iR_i^{e_i}$ with primitive distinct irreducible
factors, and put $R=\prod_iR_i$ and $E=\max_i e_i$. Since
$|Q(n)/c|$ divides $|R(n)|^E$, one has
\[
 \tau(Q(n))\le\tau(|c|)\tau(|R(n)|^E)
              \le\tau(|c|)\tau(|R(n)|)^E.
\]
Apply Lemma~\ref{lem:small} to $|R(n)|$ with $D=2jrE$, $J=\deg R$
and $\delta=1/4$.
For a fixed $L$ this bounds the summand up to a constant by
$\sum_{d\mid R(n),\ d\le x^{1/4}}\tau(d)^L$.
We use Lemma~\ref{lem:BV} with modulus range $X^{3/8}$. For every
fixed $e$, $x^{1/4}\le(x/e)^{3/8}$ once $x$ is large. Thus the
choice of $L$ precedes the choice of the friability constant.

Since $R(0)\ne0$, for each root $b\pmod d$ of $R$ put $e=(b,d)$. Then $e\mid
R(0)$ and $e$ is in a fixed finite set. The count in this residue class is
$\Psi(x/e,y;b/e,d/e)$ if $e$ is $y$-friable and zero otherwise. Here
$(b/e,d/e)=1$. For fixed $e$ and $m=d/e$ the number of relevant residues is
at most $\rho_R(em)\ll_R\tau(m)^{L_1}$, by Lemma~\ref{lem:roots}. Also
$\tau(em)^L\ll\tau(m)^L$. Applying Lemma~\ref{lem:BV} with $X=x/e$,
replacing $y$ by $X$ if necessary, gives
\begin{align*}
 S_{j,r}(x,y;Q,f)
 &\ll\sum_{e\mid\abs{R(0)}}\Psi(x/e,y)
 \left(1+\sum_{m\le x^{1/4}}\frac{\tau(m)^{L+L_1}}{\varphi(m)}\right)\\
 &\ll\Psi(x,y)(\log x)^{C_1}.
\end{align*}
The last estimate follows by bounding the sum by its Euler product, using
the local terms $1+O_{L,L_1}(1/p)$ and Mertens' estimate. This proves the
assertion. The same proof, with $2jr$ replaced by any fixed $J>0$, also
gives
\begin{equation}\label{eq:divisorbound}
 \sum_{n\in\fri}\tau(Q(n))^J\ll_{Q,J}\Psi(x,y)(\log x)^{C_J}
\end{equation}
in a range $(\log x)^{C'_J}\le y\le x$, provided $Q(0)\ne0$.
\end{proof}

Let $\rho$ denote the Dickman function, defined by $\rho(u)=1$ for $0\le
u\le1$ and by the delay differential equation $u\rho'(u)+\rho(u-1)=0$ for
$u>1$, with $\rho(u)=0$ for $u<0$. For later comparison, in the range
$y=\exp\{(\log\log x)^2\}$, Hildebrand's theorem \cite{Hildebrand},
\cite{HT}
and the classical estimate $\log\rho(u)\sim-u\log u$ as $u\to\infty$
give
\begin{equation}\label{eq:dickman}
 \Psi(x,y)\sim x\rho(u),\qquad
 \log\frac{\Psi(x,y)}{x}=-(1+o(1))\frac{\log x}{\log\log x}.
\end{equation}
Indeed $\log u\sim\log\log x$ in this range. Thus the right side of
\eqref{eq:upper} is $o(x(\log x)^{-M})$ for every fixed $M>0$ at this choice
of $y$.

\section{Harmonic prime means and CM root fields}\label{sec:prime}
Let $F$ be a fixed number field with adele ring $\mathbb A_F$.
For a prime ideal $\mathfrak p$ let $N\mathfrak p$ denote its absolute
norm. Consider a unitary cuspidal representation $\pi$ of
$\mathrm{GL}_m(\mathbb A_F)$, $m\ge2$, with tempered local components
at the finite places, or a unitary Hecke character $\pi$ whose
restriction to the unit circle at some complex place is $z\mapsto z^h$
with $h\in\Z\setminus\{0\}$. We call the latter condition nonzero
angular infinity type. Write $\lambda_\pi(\mathfrak p)$ for the first
coefficient of its standard Euler factor. We use
\begin{equation}\label{eq:harmonic}
 \sum_{N\mathfrak p\le z}\frac{\lambda_\pi(\mathfrak p)}{N\mathfrak p}
 =O_\pi(1).
\end{equation}
We record the analytic facts used here and in
Sections~\ref{sec:trunc} and~\ref{sec:dense}. In the cuspidal case
$m\ge2$, the standard $L$-function is entire. The functional
equation and boundedness of the completed function on fixed
vertical strips follow from Godement and Jacquet \cite{GJ}. Absolute convergence on
the right, Stirling's formula on the left and the
Phragm\'en--Lindel\"of principle give polynomial growth for the
finite $L$-function on fixed vertical strips. Nonvanishing at $1$
follows from Jacquet and Shalika \cite[Theorem~(1.3)]{JS}.

In the character case both $L(s,\pi)$ and $L(s,\pi^2)$ are holomorphic at $1$
\cite[Ch.~VII, \S8]{Hecke}. With $\zeta_F$ the Dedekind zeta
function, the Euler products give
\[
 \zeta_F(\sigma)^3\abs{L(\sigma,\pi)}^4\abs{L(\sigma,\pi^2)}
 \ge 1 \qquad(\sigma>1).
\]
For an unramified prime this follows on taking logarithms from
$3+4\cos t+\cos(2t)=2(1+\cos t)^2\ge0$. At a ramified prime the
middle factor is absent and the remaining logarithmic terms are
nonnegative in combination. Since $\zeta_F$ has a simple pole at $1$,
$L(1,\pi)\ne0$.

Put $\sigma=1+1/\log z$. In the logarithm of the Euler product the
terms of prime-power degree at least two are absolutely bounded.
The difference between the first-degree terms and the sum in
\eqref{eq:harmonic} is
\[
 \ll_\pi \frac1{\log z}\sum_{N\mathfrak p\le z}
        \frac{\log N\mathfrak p}{N\mathfrak p}
       +\sum_{N\mathfrak p>z}(N\mathfrak p)^{-\sigma}
 \ll_\pi 1.
\]
For the last bound use partial summation and
$\#\{\mathfrak p:N\mathfrak p\le t\}\ll_F t/\log t$.
The logarithm from the Euler product stays bounded as $\sigma\to1^+$,
which proves \eqref{eq:harmonic}. The same argument applied to $\zeta_F$
gives $\sum_{N\mathfrak p\le z}(N\mathfrak p)^{-1}=\log\log z+O_F(1)$.
Both estimates persist after omitting prime ideals of residue degree
at least two, since their reciprocal norms have a convergent sum.

\subsection{Non-CM forms}
Assume $k\ge2$ and $f$ is non-CM. For $p\nmid N$ choose a square
root $\delta_p$ of $\chi(p)$ and put $z_p=\alpha_p/\delta_p$. Then
$\abs{\delta_p}=\abs{z_p}=1$ and $\beta_p=\delta_p z_p^{-1}$. For $e\ge0$
the generating function and \eqref{eq:H} give
\begin{equation}\label{eq:localchar}
 \lambda_j(p^e)=\delta_p^{je}H_{j,e}(z_p),\qquad
 \abs{\lambda_j(p^e)}^{2r}=H_{j,e}(z_p)^{2r}.
\end{equation}
Here $H_{j,e}(z_p)$ is real because it is invariant under $z_p\mapsto
z_p^{-1}$. For $m\ge0$ put
\[
U_m(z)=z^m+z^{m-2}+\cdots+z^{-m}.
\]
Complete reducibility for $\SL_2(\C)$ gives the character identity
\[
 H_{j,e}(z)^{2r}=\sum_{\substack{0\le m\le2rje\\m\text{ even}}}b_mU_m(z),
\]
where $b_m=b_m(j,e,r)$ is the multiplicity of $\Sym^m(\C^2)$
in $W_{j,e}^{\otimes2r}$. The highest possible weight is $2rje$,
and $-I$ acts trivially on the tensor power, so only even $m$ occur.
Every finite-dimensional irreducible algebraic $\SL_2(\C)$-module is self-dual. Consequently
$W_{j,e}^{\otimes2}$ has a nonzero invariant, and its $r$th
tensor power gives $b_0\ge1$. Subtracting the coefficient of
$z^2$ from that of $z^0$ gives $b_0=\kappa_e$.
Since $\lambda_{\Sym^m f}(p)=\delta_p^m U_m(z_p)$ for $m>0$, we obtain
\begin{equation}\label{eq:abschar}
 \abs{\lambda_j(p^e)}^{2r}=
 \sum_{\substack{0\le m\le 2rje\\m\text{ even}}}b_m\chi(p)^{-m/2}\lambda_{\Sym^m f}(p).
\end{equation}
The summand $m=0$ means the constant $b_0$. For even $m>0$ the
quantity $\chi(p)^{-m/2}\lambda_{\Sym^m f}(p)$ is the first coefficient
of the unitary cuspidal twist $\Sym^m f\otimes\chi^{-m/2}$, by
Newton--Thorne \cite[Theorem~A]{NT}.
Here and below one may first take a regular algebraic twist and
then undo the corresponding norm twist in the lift to recover the
unitary normalization.

Let $R\in\Z[X]$ be primitive and irreducible, with root field
$F=\Q(\theta)$, and write $\rho_R(p)$ for its root count. Outside a finite
set, $\rho_R(p)$ is the number of degree-one primes of $F$ above $p$.
Indeed, if $a_R$ is the leading coefficient of $R$, then
$a_R\theta$ is integral. Exclude the primes dividing $a_R$,
$\disc(R)$ or the index $[\mathcal O_F:\Z[a_R\theta]]$, where
$\mathcal O_F$ is the ring of integers of $F$. Dedekind's factorization
theorem gives the assertion, since scaling by $a_R$ preserves the number
of distinct linear factors modulo the remaining primes. Thus
\begin{equation}\label{eq:rootmean}
 \sum_{p\le z}\frac{\rho_R(p)}p=\log\log z+O_R(1).
\end{equation}
If $F$ is totally real, the cuspidal base change of each symmetric power
exists by Clozel--Newton--Thorne \cite[Theorem~1.1]{CNT}. The finite-order
twist pulls back by the norm. At an unramified degree-one prime its first
coefficient agrees with the coefficient over $\Q$. Formula
\eqref{eq:harmonic} gives, omitting $p\mid N$,
\begin{equation}\label{eq:rootU}
 \sum_{\substack{p\le z\\p\nmid N}}\frac{\rho_R(p)U_m(z_p)}p=O(1)\quad(m>0\text{ even}).
\end{equation}
When $F/\Q$ is abelian the action on the roots is regular.
By character orthogonality, away from the exceptional primes,
\[
 \rho_R(p)=\sum_{\xi\in\widehat{\Gal(F/\Q)}}\xi(p),
\]
where the sum runs over the characters of $\Gal(F/\Q)$, viewed as
Dirichlet characters by reciprocity. Each twist of a cuspidal
symmetric power is cuspidal. Applying \eqref{eq:harmonic} over $\Q$
to these twists proves \eqref{eq:rootU} in this case as well.
Combining \eqref{eq:abschar}--\eqref{eq:rootU} yields
\begin{equation}\label{eq:noncmmean}
 \sum_{p\le z}\frac{\rho_R(p)(\abs{\lambda_j(p^e)}^{2r}-1)}p
 =(\kappa_e-1)\log\log z+O(1).
\end{equation}
For $R(X)=X$ this gives the unweighted prime mean, since $\rho_R(p)=1$.

For $e\ge1$ the multiplicity formula below is
\cite[Lemma~2.1]{Wang} with the power of the argument equal to
$e$ and the moment order equal to $2r$. The case $e=0$ follows
from $H_{j,0}=1$. We recall the proof to compare the non-CM
multiplicity with the two CM indices in Table~\ref{tab:multiplicities}.

\begin{table}[htbp]
\caption{Multiplicities for small symmetric powers and moment orders}
\label{tab:multiplicities}
\centering
\renewcommand{\arraystretch}{1.11}
\begin{tabular}{cccrrrrr}\toprule
$j$&$e$&$r$&$\kappa_e$&$A_e$&$B_e$&$\kappa_e^{\rm CM}$&$\kappa_e'$\\\midrule
1&1&1&1&2&0&1&1\\
1&1&2&2&6&0&3&3\\
1&2&1&1&3&1&2&1\\
1&2&2&3&19&1&10&9\\
2&2&1&2&8&4&6&2\\
2&2&2&16&196&16&106&90\\
3&2&1&2&16&4&10&6\\
3&2&2&44&1124&16&570&554
\\\bottomrule
\end{tabular}
\end{table}

\begin{proposition}[Coefficient extraction formula]\label{prop:coeffextract}
Put
\[
 C_m(j,e,r)=[z^m]H_{j,e}(z)^{2r}.
\]
For each $m\ge0$, the multiplicity of $U_m$ in the expansion of
$H_{j,e}^{2r}$ is
\[
 b_m(j,e,r)=C_m(j,e,r)-C_{m+2}(j,e,r).
\]
In particular,
\[
 \kappa_e=C_0(j,e,r)-C_2(j,e,r).
\]
In the CM case,
\[
 \kappa_e^{\CM}=\frac{C_0(j,e,r)+H_{j,e}(\mathrm i)^{2r}}2,\qquad
 \kappa'_e=\frac{C_0(j,e,r)-H_{j,e}(\mathrm i)^{2r}}2.
\]
\end{proposition}
\begin{proof}
Since
\[
 U_m(z)=z^m+z^{m-2}+\cdots+z^{-m},
\]
the coefficient of \(z^m\) in \(\sum_{\ell\ge m,\ \ell\equiv m\ (2)}
b_\ell U_\ell(z)\) is \(\sum_{\ell\ge m,\ \ell\equiv m\ (2)}b_\ell\).
Subtracting the coefficient of \(z^{m+2}\) leaves \(b_m\).
The CM formula is the definition \eqref{eq:cmindices}, with
\(A_e=C_0(j,e,r)\) and \(B_e=H_{j,e}(\mathrm i)^{2r}\).
\end{proof}

\begin{remark}[Closed forms in the standard two-dimensional case]
For \(j=e=1\), one has \(H_{1,1}(z)=z+z^{-1}\). Hence
\[
 C_0(1,1,r)=\binom{2r}{r},\qquad
 C_2(1,1,r)=\binom{2r}{r-1},
\]
and therefore
\[
 \kappa_1=\frac1{r+1}\binom{2r}{r}.
\]
Thus the non-CM multiplicity is the \(r\)-th Catalan number. Since
\(H_{1,1}(i)=0\), the CM parameters are
\[
 \kappa_1^{\CM}=\kappa'_1=\frac12\binom{2r}{r}.
\]
For \(r=1,2,3,4\), the non-CM values are \(1,2,5,14\), and the CM values
\(\kappa_1^{\CM}\) are \(1,3,10,35\).

For \(j=1,e=2\), \(H_{1,2}(z)=z^2+1+z^{-2}=U_2(z)\).
The coefficient extraction formula gives
\[
 \kappa_2=[z^0](z^2+1+z^{-2})^{2r}
          -[z^2](z^2+1+z^{-2})^{2r}.
\]
More explicitly,
\[
 \kappa_2=
 \sum_{a=0}^{r}\frac{(2r)!}{a!^2(2r-2a)!}
 -
 \sum_{a=0}^{r-1}
 \frac{(2r)!}{a!(a+1)!(2r-2a-1)!}.
\]
For \(r=1,2\), this gives \(\kappa_2=1,3\), respectively.
\end{remark}

For a further example,
\[
 H_{2,2}(z)=z^4+z^2+2+z^{-2}+z^{-4}=U_4(z)+U_0(z),
\]
so the constant representation occurs twice in \(H_{2,2}^2\) and sixteen times
in \(H_{2,2}^4\). Indeed the Clebsch--Gordan identity
$U_4^2=U_8+U_6+U_4+U_2+U_0$ gives invariant multiplicities
$1,0,1,1,5$ in $U_4^a$ for $a=0,1,2,3,4$, respectively. The expansion
of $(U_4+U_0)^4$ thus gives $1+6+4+5=16$.

\subsection{CM forms and arbitrary root fields}
Assume $k\ge2$ and let $f$ have CM by $K$, with inducing unitary
Hecke character $\psi$. Its angular exponent is $\pm(k-1)$.
For the nonidentity automorphism $c$ of $K/\Q$ write
$\psi^c(\mathfrak a)=\psi(\mathfrak a^c)$. At an unramified split prime
$p\mathcal O_K=\mathfrak p\overline{\mathfrak p}$ the Satake parameters
are $\psi(\mathfrak p)$ and $\psi^c(\mathfrak p)$. Thus in
\eqref{eq:localchar}, which is a local identity valid also for CM
forms, we may take $z_p^2=\psi(\mathfrak p)/\psi^c(\mathfrak p)$.
At inert unramified primes the trace is zero and the parameters are
opposite numbers of modulus one. Dividing by a square root of the
determinant gives $\mathrm i,-\mathrm i$ up to order, so the absolute moment is $B_e$.

Write
\[
 H_{j,e}(z)^{2r}
 =A_e+\sum_{h=1}^{rje}c_h(z^{2h}+z^{-2h}),
 \qquad c_h=[z^{2h}]H_{j,e}(z)^{2r}\in\Z_{\ge0}.
\]
For a Hecke character $\xi$ of $K$ let $\AI_{K/\Q}(\xi)$ denote
its automorphic induction and $\lambda_{\AI_{K/\Q}(\xi)}(p)$ its
first local coefficient. At unramified primes this coefficient is
$\xi(\mathfrak p)+\xi(\overline{\mathfrak p})$ in the split case and
zero in the inert case, by the Euler product over $K$. Write $\chi_K$
for the associated quadratic Dirichlet character. As
$\kappa_e^{\CM}+\kappa_e'=A_e$ and $\kappa_e^{\CM}-\kappa_e'=B_e$, we get
\begin{equation}\label{eq:cmdecomp}
 \abs{\lambda_j(p^e)}^{2r}=\kappa_e^{\rm CM}+\kappa_e'\chi_K(p)
 +\sum_{h=1}^{rje}c_h\lambda_{\AI_{K/\Q}((\psi/\psi^c)^h)}(p)
\end{equation}
at unramified primes. The common phase disappears in the absolute
moment, so this identity holds for arbitrary nebentypus.

The two numbers in \eqref{eq:cmindices} also have a representation-theoretic
interpretation. Let $T$ be the diagonal torus of $\mathrm{SU}(2)$.
The $T$-invariant subspace of $W_{j,e}^{\otimes 2r}$ has dimension $A_e$.
A representative $w=\left(\begin{smallmatrix}0&1\\-1&0\end{smallmatrix}\right)$
of the nonidentity component of the normalizer exchanges the opposite
nonzero weight spaces. Its trace on the invariant subspace therefore
equals its full trace $B_e$, since its eigenvalues on $\C^2$ are
$\mathrm i,-\mathrm i$. On this subspace $w^2$ acts trivially. Its $+1$ and $-1$
eigenspaces have dimensions $\kappa_e^{\CM}$ and $\kappa_e'$,
respectively, giving the multiplicities of the trivial and component
characters.

Let $F=\Q(\theta)$ be the root field of any primitive irreducible $R$,
and put $E=FK$. Write $d_M(p)$ for the number of degree-one primes
above $p$ in a number field $M$. If $K\nsubseteq F$, then $[E:F]=2$.
Outside a finite set, each degree-one prime of $F$ above $p$ gives
two degree-one primes of $E$ when $p$ splits in $K$, and none when
$p$ is inert. Thus $d_E(p)=\rho_R(p)(1+\chi_K(p))$.
If $K\subseteq F$, each degree-one prime of $F$ lies above a degree-one
prime of $K$, so $\rho_R(p)\chi_K(p)=\rho_R(p)$ away from the exceptional
primes. Applying the prime-ideal estimate used in \eqref{eq:rootmean}
to $F$ and $E$ yields
\begin{equation}\label{eq:cmquad}
 \sum_{p\le z}\frac{\rho_R(p)\chi_K(p)}p
 =\one_{K\subseteq F}\log\log z+O(1).
\end{equation}
Fix $h\ge1$ and put $\xi=(\psi/\psi^c)^h$. For $K\nsubseteq F$,
each split pair over a degree-one prime of $F$ has relative norms
$\mathfrak p,\overline{\mathfrak p}$ in $K$. Thus the sum of
$\rho_R(p)\lambda_{\AI_{K/\Q}(\xi)}(p)/p$ over good primes $p\le z$
equals the degree-one prime-ideal sum of $\xi\circ N_{E/K}$ over $E$
with the same omissions. Here $N_{M/K}$ denotes the relative norm.
For $K\subseteq F$, one obtains the sum for the two characters
$\xi\circ N_{F/K}$ and $\xi^c\circ N_{F/K}$ over $F$. In both cases
each complex place above $K$ inherits an angular exponent of absolute
value $2h(k-1)$. These sums are $O(1)$ by \eqref{eq:harmonic}.
Together with \eqref{eq:rootmean}, \eqref{eq:cmdecomp} and
\eqref{eq:cmquad}, this proves
\begin{equation}\label{eq:cmmean}
 \sum_{p\le z}\frac{\rho_R(p)(\abs{\lambda_j(p^e)}^{2r}-1)}p
 =\left(\kappa_e^{\rm CM}-1+\one_{K\subseteq F}\kappa_e'\right)\log\log z+O(1).
\end{equation}

\subsection{A Rankin--sieve estimate}
Let $g$ be a nonnegative multiplicative function such that $g(1)=1$ and
$g(p^\nu)\ll(\nu+1)^D$ with a fixed exponent $D$. Suppose that $Q$ is
primitive and has the factorization \eqref{eq:factor}, and that
\begin{align}
 \sum_{p\le z}\frac{g(p^a)}p
 &=\varkappa\log\log z+O(1),\label{eq:ass1}\\
 \sum_{p\le z}\frac{\rho_i(p)(g(p^{e_i})-1)}p
 &=\beta_i\log\log z+O(1).\label{eq:ass2}
\end{align}
Here $g(p^0)=1$, $\varkappa\ge0$, and $\beta=\sum_i\beta_i$.
We shall prove
\begin{equation}\label{eq:rankinabstract}
 \sum_{n\in\mathcal S(x,y)}g(Q(n))
 \ll x^{1-\sigma}(\log y)^{\varkappa}(\log x)^{\beta-1},
 \qquad \sigma=\frac B{\log y},
\end{equation}
for every fixed $B>0$ and $y_0\le y\le x$. The constant $y_0$ is sufficiently
large in terms of the fixed data and $B$.

Set $h_y(m)=m^\sigma\one_{P^+(m)\le y}$ and $F_y(m,n)=h_y(m)g(n)$.
We check the hypotheses of Henriot \cite[Theorem~5 and Corollary~1]{Henriot}
in the form corrected in \cite{HenriotErr}. The polynomials $X,Q(X)$
are primitive. Let $d=\deg(XQ)$, and take the interval and height
parameters in that theorem both equal to $1/2$. For the interval
$(T,2T]$ both size restrictions then hold for all sufficiently large $T$,
as the polynomial is fixed. Choose $0<\varepsilon_0<1/(100d(d+2))$
and then $y_0$ large enough that $\sigma\le\min(\varepsilon_0/2,1/8)$.
For $(a_1a_2,b_1b_2)=1$ we have
$F_y(a_1b_1,a_2b_2)=F_y(a_1,a_2)F_y(b_1,b_2)$.
If $\Omega(n)$ counts prime factors with multiplicity, there are
constants $A_0,B_0\ge1$ independent of $y$ such that
\[
 F_y(a_1,a_2)\le\min\{A_0^{\Omega(a_1a_2)},
                             B_0(a_1a_2)^{\varepsilon_0}\}.
\]
Indeed $h_y(p^\nu)\le e^{B\nu}$, and $g(p^\nu)\ll(\nu+1)^D$
gives both $g(m)\le A_0^{\Omega(m)}$ for suitable $A_0\ge e^B$
and $g(m)\ll_{\varepsilon_0}m^{\varepsilon_0/2}$.

On the distinct irreducible factors $X,R_1,\ldots,R_s$ the
induced function in the divisor sum is
\[
 \widetilde F_y(n_0,\ldots,n_s)
   =h_y(n_0)\,g\Bigl(n_0^a\prod_{i=1}^s n_i^{e_i}\Bigr).
\]
In particular, $X$ contributes just one divisor variable even
when $a>0$. This accounts for the factor $g(p^a)$ in
\eqref{eq:ass1}.

Let $P(X)=X\prod_iR_i(X)$ be the squarefree part of $XQ(X)$.
The exceptional set contains primes dividing its leading coefficient,
its discriminant or any pairwise resultant of its factors. Include
also all primes up to $d$ and all primes up to $2e^B$. These finitely
many primes cost a bounded factor, uniformly in $y$. Indeed, in the
corrected Corollary~1 the exceptional factors at primes dividing the
leading coefficient or discriminant involve only bounded exponents.
At the additional primes the geometric decay from the denominator
$p^\nu$ dominates $p^{\sigma\nu}$ times any fixed power of $\nu+1$.

At any remaining prime $p$, all the factors of $P$ have disjoint simple
roots. The local sieve factor is $1-(1+\sum_i\rho_i(p))/p$.
Extending the nonnegative divisor sum of Corollary~1 to an Euler
product introduces the factor
\[
 1+\sum_{\nu\ge1}\frac{h_y(p^\nu)g(p^{a\nu})}{p^\nu}
 +\sum_i\rho_i(p)\sum_{\nu\ge1}\frac{g(p^{e_i\nu})}{p^\nu}.
\]
Here the first sum corresponds to the factor $X$, which occurs also
in $Q$ with multiplicity $a$. The terms with $\nu\ge2$ are
$O(p^{-2})$ uniformly in $y$, since $e^B/p<1/2$. Multiplying these
factors and using $1+t\le e^t$ gives
\begin{align}
 \sum_{T<n\le2T}h_y(n)g(Q(n))
 \ll T\exp\biggl\{
 &\sum_{p\le T}\frac{h_y(p)g(p^a)-1}{p}\notag\\
 &+\sum_i\sum_{p\le T}\frac{\rho_i(p)(g(p^{e_i})-1)}p
 \biggr\}.\label{eq:rankindyadic}
\end{align}
The finitely many small primes may be restored at bounded cost. This also
explains directly why a fixed prime divisor creates no difficulty for the
upper estimate.

Since $g(p^a)$ is uniformly bounded and
\[
 0\le p^\sigma-1\le Be^B\frac{\log p}{\log y}\qquad(p\le y),
\]
we have
\[
 \sum_{p\le\min(T,y)}\frac{(p^\sigma-1)g(p^a)}p=O_B(1).
\]
Equations \eqref{eq:ass1} and \eqref{eq:ass2} now turn
\eqref{eq:rankindyadic} into
\[
 \sum_{T<n\le2T}h_y(n)g(Q(n))
 \ll T\{\log\min(T,y)\}^{\varkappa}(\log T)^{\beta-1}.
\]
For friable $n$ in this interval, $h_y(n)\ge T^\sigma$. On the dyadic
intervals with $T\ge\sqrt x/2$, we have $\log T\asymp\log x$ and
$\log\min(T,y)\le\log y$. Since $\sigma\le1/8$, the geometric sum is bounded
by the right side of \eqref{eq:rankinabstract}. Finally,
$g(Q(n))\ll n^{1/2}$, after adjusting the fixed implicit constant, so the
terms with $n\le\sqrt x$ contribute $O(x^{3/4})$. This is absorbed by the
right side of \eqref{eq:rankinabstract}, which is
$x^{1-\sigma}$ times fixed powers of logarithms. This proves
\eqref{eq:rankinabstract} for primitive $Q$.

For completeness, the content $c_Q$ in \eqref{eq:factor} causes no change
to the logarithmic exponents. At a prime $p\mid c_Q$ put $t_p=\ord_p(c_Q)$
and, for $\nu\ge1$, replace $g(p^\nu)$ by
\[
 \widetilde g(p^\nu)=\max\bigl(1,\max_{0\le t\le t_p}g(p^{\nu+t})\bigr),
 \qquad \widetilde g(1)=1.
\]
At other primes keep $\widetilde g(p^\nu)=g(p^\nu)$. There is a fixed
$C_Q$ such that $g(c_Qm)\le C_Q\widetilde g(m)$ for every $m$.
The modified function still has polynomial prime-power growth and has the
same harmonic prime means, since only finitely many primes were changed.
Applying the primitive-polynomial estimate to $Q/c_Q$ proves
\eqref{eq:rankinabstract} for general $Q$.

\begin{proof}[Proof of Theorem~\ref{th:rankin}]
Take $g(m)=\abs{\lambda_j(m)}^{2r}$, which satisfies the growth
hypothesis by \eqref{eq:ram}. For each $R_i$, \eqref{eq:ass2}
follows from \eqref{eq:noncmmean} or \eqref{eq:cmmean}. When $a>0$,
apply the same formula with $R=X$, $e=a$ and add $\sum_{p\le z}1/p$
to get \eqref{eq:ass1}. The root field for $X$ is $\Q$, so the CM
indicator there vanishes. When $a=0$, \eqref{eq:ass1} holds with
$\varkappa=1$. Inserting the resulting parameters in
\eqref{eq:rankinabstract} and using $x^{-\sigma}=e^{-Bu}$ and
$\log y/\log x=1/u$ gives \eqref{eq:rankin}.
\end{proof}

\begin{corollary}\label{cor:weightone}
Let $f$ have weight one and fix $j,r\ge1$. Let $Q$ have the factorization
\eqref{eq:factor}. Let $L/\Q$ be a finite Galois extension containing the
field cut out by the Artin representation $\rho_f$ and the splitting fields
of the $R_i$, and put $G=\Gal(L/\Q)$. Formula \eqref{eq:rankin} holds with
\begin{align*}
 \varkappa&=\frac1{\abs G}\sum_{\gamma\in G}\abs{\tr W_{j,a}(\rho_f(\gamma))}^{2r},\\
 \beta&=\sum_i\frac1{\abs G}\sum_{\gamma\in G}\#\Fix_{\mathcal R_i}(\gamma)
 \left(\abs{\tr W_{j,e_i}(\rho_f(\gamma))}^{2r}-1\right).
\end{align*}
Here $\mathcal R_i$ denotes the root set of $R_i$ in $L$ and
$\Fix_{\mathcal R_i}(\gamma)$ the subset fixed by $\gamma$.
We use $W_{j,e}$ as the natural polynomial representation of
$\mathrm{GL}_2(\C)$, with $W_{j,0}$ trivial.
\end{corollary}
\begin{proof}
Outside a finite set the trace of $W_{j,e}(\rho_f(\mathrm{Fr}_p))$
equals $\lambda_j(p^e)$ in the chosen Frobenius convention, and
$\rho_i(p)=\#\Fix_{\mathcal R_i}(\mathrm{Fr}_p)$ by factorization
modulo $p$. Effective Chebotarev \cite{LO} for the fixed extension $L/\Q$,
followed by partial summation, gives \eqref{eq:ass1} and \eqref{eq:ass2}
with exactly these class-function means (any fixed exceptional real zero
contributes a bounded harmonic error). The growth condition follows from
finite image and the Artin Euler factors. Now apply
\eqref{eq:rankinabstract}. This proof uses no holomorphy
conjecture for Artin $L$-functions.
\end{proof}

\begin{remark}
Assume $k\ge2$. For $j=r=1$ one has $\kappa_e=1$ for all $e\ge1$, since
$H_{1,e}=U_e$. If $Q$ is an irreducible quadratic with nonzero constant
term, the non-CM second moment satisfies $S_{1,1}\ll xe^{-Bu}/u$. For a CM
form the corresponding bound has an additional factor $\log x$ precisely
when the quadratic root field is its CM field. More generally, for $j=e=1$
the exponents of $\log x$ in \eqref{eq:rankin} for an irreducible quadratic
are, respectively,
\[
 \frac{1}{r+1}\binom{2r}{r}-1,\qquad
 \frac12\binom{2r}{r}-1,\qquad \binom{2r}{r}-1,
\]
for non-CM, CM with different root field, and CM with matching root field.
These exponents describe the upper bound only.
\end{remark}

\begin{remark}[A quadratic polynomial and the CM field]
Assume $k\ge2$. Let $Q(X)=X^2+D$, where $D>0$ is squarefree and
$-D$ is a fundamental discriminant. Its root field is $F=\Q(\sqrt{-D})$.
For $p\nmid 2D$, the quadratic character $\chi_{-D}$ satisfies
$\rho_Q(p)=1+\chi_{-D}(p)$. The exclusion of $2$ matters even when
it is unramified in $F$. For example, when $D=3$, the polynomial
has one root modulo $2$ and $\chi_{-3}(2)=-1$.
With $j=e=1$, Theorem~\ref{th:rankin} gives the following exponents
of $\log x$ in \eqref{eq:rankin}.
\[
 \begin{array}{c|ccc}
 r & \text{non-CM} & \text{CM with }K\ne F & \text{CM with }K=F\\ \hline
 1 & 0 & 0 & 1\\
 2 & 1 & 2 & 5
 \end{array}
\]
Relative to the case $K\ne F$, the increase for $K=F$ is $\kappa'_1$ by the
quadratic character term
in \eqref{eq:cmdecomp} and the identity \eqref{eq:cmquad}.
\end{remark}

\section{Cancellation in the divisor coefficients}\label{sec:trunc}

Throughout this section and Section~\ref{sec:shift} we assume the
hypotheses on $f,j,Q$ in Theorem~\ref{th:trunc}. If $Q=X+1$ either
case of the theorem may be used. Write
\[
 b(m)=h_j(m)\rho_Q(m),\qquad
 \Delta_{Q,v}(m)=\prod_{p^\nu\Vert m}\Delta_{p,Q,v}(\nu).
\]
In the shift case $\rho_Q(m)=1$. The functions $b$ and
$\Delta_{Q,v}$ are multiplicative, with value one at $1$.
Equations \eqref{eq:ram} and \eqref{eq:unitclass}--\eqref{eq:shiftclass}
and Lemma~\ref{lem:roots} give
\begin{equation}\label{eq:coeffbounds}
 |h_j(p^\nu)|\le 2(\nu+1)^{2j},\qquad
 |b(p^\nu)|+p^\nu |h_j(p^\nu)|\Delta_{p,Q,v}(\nu)
 \ll_{j,Q}(\nu+1)^{2j}
\end{equation}
for $\nu\ge1$, uniformly in $v\in[3/4,1]$. Indeed, for $Q=X+h$
and $p\mid h$ the extra factor $p^{(1-v)\min(\nu,s_p)}$ is at
most $h^{1/4}$. It follows that the multiplicative functions
in \eqref{eq:coeffbounds} are bounded in absolute value by a fixed
power of $\tau$.

\subsection{The automorphic factors}
For $p\nmid N$ use $z_p$ and $U_m$ as in Section~\ref{sec:prime}.
By the Clebsch--Gordan identity,
\begin{equation}\label{eq:hjprime}
 h_j(p)=|\lambda_j(p)|^2-1=U_j(z_p)^2-1
       =\sum_{a=1}^j U_{2a}(z_p).
\end{equation}
Thus the trivial character cancels. For $1\le a\le j$ put
$\pi_a=\Sym^{2a}f\otimes\chi^{-a}$, taking the inducing primitive
character in the twist. Its first coefficient at $p\nmid N$ is
$U_{2a}(z_p)$.

Let $F$ be the root field of $Q$, so $F=\Q$ for a shift.
Fix a finite set $\mathcal B$ of rational primes containing those
dividing $N$, all exceptions to the degree-one prime interpretation
of $\rho_Q(p)$ in Section~\ref{sec:prime}, the primes ramified in $F$,
and the primes dividing $h$ for $Q=X+h$.
A superscript $(\mathcal B)$ on an $L$-function means that all
Euler factors over these primes are omitted. If $F$ is totally real, put
\[
 \mathcal L(s)=\prod_{a=1}^j
   L^{(\mathcal B)}(s,\BC_{F/\Q}(\pi_a)).
\]
If $F/\Q$ is abelian we may instead take
\[
 \mathcal L(s)=
 \prod_{a=1}^j\ \prod_{\xi\in\widehat{\Gal(F/\Q)}}
    L^{(\mathcal B)}(s,\pi_a\otimes\xi),
\]
where the characters are viewed as Dirichlet characters by class
field theory. Cuspidality follows from
\cite[Theorem~A]{NT} and \cite[Theorem~1.1]{CNT} as in
Section~\ref{sec:prime}. The analytic facts recorded there give
entireness, polynomial growth on fixed vertical strips and
nonvanishing at $1$. Omitting the factors above $\mathcal B$
multiplies each $L$-function by finitely many polynomials in
$p^{-s}$, all nonzero at $s=1$ by temperedness.

Write $\mathcal L_p(s)$ for the product of the factors over $p$,
equal to one for $p\in\mathcal B$. In both constructions the
coefficient of $p^{-s}$ is $b(p)$ at $p\notin\mathcal B$. In the
first construction prime ideals of residue degree at least two
make no contribution to this coefficient. In the second, the
character sum is $\rho_Q(p)$. The inverse $\mathcal L_p(s)^{-1}$
is a polynomial in $p^{-s}$ of bounded degree with bounded
coefficients. Here we use the unitary normalization and the
bounds on the good Satake parameters.

\subsection{Two families of Dirichlet series}
For an integer $R\ge1$ and $3/4\le v\le1$, define
\[
 \mathfrak{b}_R(m)=\one_{(m,R)=1}\frac{m\,b(m)}{\varphi(m)},\qquad
 \mathfrak{a}_v(m)=m\,h_j(m)\Delta_{Q,v}(m).
\]
We first allow the primes of $R$ to be removed uniformly. This
will let us impose a divisibility condition on the original
harmonic sum.

\begin{lemma}\label{lem:analytic}
There are constants $\delta>0$ and $K_1\ge1$ such that, uniformly
for $Z\ge1$, $R\ge1$ and $3/4\le v\le1$,
\begin{align}
 \left|\sum_{m\le Z}\mathfrak{b}_R(m)\right|&\ll K_1^{\omega(R)} Z^{1-\delta},
                    \label{eq:cancelB}\\
 \left|\sum_{m\le Z}\mathfrak{a}_v(m)\right|&\ll Z^{1-\delta}.
                    \label{eq:cancelA}
\end{align}
In particular,
\begin{equation}\label{eq:harmonicR}
 \left|\sum_{\substack{m\le Z\\(m,R)=1}}\frac{b(m)}{\varphi(m)}\right|
 \ll K_1^{\omega(R)},\qquad
 \left|\sum_{m>Z}h_j(m)\Delta_{Q,v}(m)\right|\ll Z^{-\delta}.
\end{equation}
\end{lemma}

\begin{proof}
Let $a$ stand for either $\mathfrak{b}_R$ or $\mathfrak{a}_v$, and initially take $\Re s>1$.
Define
\begin{align}
 D_a(s)&=\sum_{m\ge1}a(m)m^{-s}=\mathcal L(s)\prod_p G_{a,p}(s),
                                   \label{eq:analyticfactor}\\
 G_{a,p}(s)&=\left(1+\sum_{\nu\ge1}a(p^\nu)p^{-\nu s}\right)
                         \mathcal L_p(s)^{-1}.\notag
\end{align}
Let $\sigma=\Re s\ge1/2+\eta$ with $\eta>0$. For
$p\notin\mathcal B$, the coefficient of $p^{-s}$ in
$\mathcal L_p(s)^{-1}$ is $-b(p)$. The higher coefficients of
this polynomial are bounded, so \eqref{eq:coeffbounds} gives
\[
 G_{a,p}(s)=1+\{a(p)-b(p)\}p^{-s}+O_\eta(p^{-2\sigma}).
\]
The two linear coefficients satisfy
\[
 \begin{aligned}
 \mathfrak b_R(p)-b(p)&=\frac{b(p)}{p-1}
                  =O(p^{-1}) &&(p\nmid R),\\
 \mathfrak a_v(p)-b(p)&=b(p)\frac{p^{-1}-p^{-v}}{1-p^{-1}}
                  =O(p^{-v}).
 \end{aligned}
\]
It follows uniformly for $3/4\le v\le1$ that
\[
 \begin{aligned}
 G_{\mathfrak b_R,p}(s)&=1+O_\eta(p^{-2\sigma}+p^{-1-\sigma})
                                      &&(p\nmid R),\\
 G_{\mathfrak a_v,p}(s)&=1+O_\eta(p^{-2\sigma}+p^{-3/4-\sigma}).
 \end{aligned}
\]
At $p\mid R$ we have exactly
$G_{\mathfrak{b}_R,p}(s)=\mathcal L_p(s)^{-1}$, uniformly bounded for
$\sigma\ge3/4$. At the fixed primes in $\mathcal B$ the correcting
factors are holomorphic on $\sigma>0$ and uniformly bounded on
$\sigma\ge3/4$. This construction only multiplies by inverse
standard Euler factors, so zeros of the series in parentheses in
\eqref{eq:analyticfactor} cause no poles.

The products in \eqref{eq:analyticfactor} converge absolutely
and locally uniformly in $\sigma>1/2$ for each $R$ or $v$.
On $3/4\le\sigma\le2$ we obtain for some $M\ge1$
\[
 |D_a(s)|\ll K(a)(1+|\Im s|)^M,\qquad
 K(\mathfrak{b}_R)=K_1^{\omega(R)},\quad K(\mathfrak{a}_v)=1 .
\]
To pass to sharp cutoffs, take a smooth $V_\xi$ equal to one on
$[0,1]$, zero on $[1+\xi,\infty)$ and satisfying
$0\le V_\xi\le1$, $V_\xi^{(i)}\ll_i\xi^{-i}$ for $0<\xi<1$.
Integration by parts gives on this strip
\[
 \widehat V_\xi(s)=\int_0^\infty V_\xi(t)t^{s-1}\,dt
 \ll_J (1+|\Im s|)^{-1}
 \min\{1,(\xi(1+|\Im s|))^{-J}\}.
\]
Mellin inversion and a shift to $\Re s=3/4$, with $J>M+1$,
give $\sum_m a(m)V_\xi(m/Z)\ll K(a)Z^{3/4}\xi^{-M}$.
Since $|a(m)|\ll_\epsilon m^\epsilon$ uniformly by
\eqref{eq:coeffbounds}, we have
\[
 \sum_{m\le Z}a(m)\ll_\epsilon
 K(a)Z^{3/4}\xi^{-M}+(\xi Z+1)Z^\epsilon .
\]
For $Z\ge2$ take $c=1/(16(M+1))$, $\xi=Z^{-c}$ and $\epsilon=c/4$.
The exponent in the first term is $3/4+cM<13/16$. The transition
interval contributes $O(Z^{1-3c/4}+Z^{c/4})$.
Both assertions follow with $\delta=3c/4$, including
$1\le Z<2$ by enlargement of the constant. Partial summation
proves \eqref{eq:harmonicR}.
\end{proof}

\subsection{Convergence and positivity of the local product}

\begin{proposition}\label{prop:constant}
Uniformly for $3/4\le v\le1$ and $D\ge1$ we have
\begin{equation}\label{eq:modelsum}
 \sum_{d\le D}h_j(d)\Delta_{Q,v}(d)=\mathcal C_{j,f,Q}(v)+O(D^{-\delta}).
\end{equation}
The product \eqref{eq:const} has the convergence, positivity and
continuity properties asserted in Theorem~\ref{th:trunc}, and
\eqref{eq:shiftres} holds.
\end{proposition}

\begin{proof}
By Lemma~\ref{lem:analytic} and continuity from the right at $1$,
the infinite series in \eqref{eq:modelsum} equals
$\mathcal L(1)\prod_pG_{\mathfrak{a}_v,p}(1)$. To identify the product in
prime order we justify the convergence of the partial Euler
products of $\mathcal L$ at $1$.

Put $c(p)=b(p)$ for $p\notin\mathcal B$ and $c(p)=0$
otherwise. For $\tau>0$ the logarithm of $\mathcal L(1+\tau)$
defined by its Euler product differs from
$\sum_pc(p) p^{-1-\tau}$ by a function continuous at $\tau=0$,
since the higher prime-power terms converge absolutely there.
As $\mathcal L(1)\ne0$, this branch of the logarithm has a finite
limit. Temporarily omitting $p=2$, set
\[
 u_k=\sum_{\e^k\le p<\e^{k+1}}\frac{c(p)}{p}\qquad(k\ge1).
\]
The elementary prime-counting upper bound gives
$\sum_{\e^k\le p<\e^{k+1}}|c(p)|/p\ll1/k$.
The difference between $\sum_{k\ge1}u_k\e^{-k\tau}$ and
$\sum_{p>2}c(p) p^{-1-\tau}$ is therefore
$O(\tau\sum_{k\ge1}\e^{-k\tau}/k)=o(1)$ as $\tau\to0^+$.
Littlewood's Tauberian theorem for Abel sums with coefficients
$O(1/k)$ \cite[Theorem~90]{Hardy} gives convergence of $\sum_k u_k$ to the
same limit. The bound on each partial block now gives convergence
in increasing prime order. Restoring $p=2$ and the higher terms
proves $\prod_{p\le z}\mathcal L_p(1)\to\mathcal L(1)$.

It follows from \eqref{eq:analyticfactor} that \eqref{eq:const}
converges uniformly in $v$, since only the absolutely convergent
correction depends on $v$. The tail in \eqref{eq:harmonicR}
proves \eqref{eq:modelsum}. The factor at $p$ is
\[
 \int_{\Z_p}g_j(p^{\ord_p Q(t)})\,d\mu_{p,v}(t),
\]
as follows by expanding $g_j(p^a)=\sum_{\nu=0}^a h_j(p^\nu)$
and using \eqref{eq:coeffbounds}. The finite set of roots in
$\Z_p$ has measure zero. If $p\nmid Q(0)$, the integrand equals
one on $p\Z_p$. For a shift with $p\mid h$, it equals one on the
units. Thus every local factor is positive. Each
$G_{\mathfrak{a}_v,p}(1)$ is nonzero, and absolute convergence of the
correction and $\mathcal L(1)\ne0$ give $\mathcal C_{j,f,Q}(v)>0$.

At $p\notin\mathcal B$ the variation of $G_{\mathfrak{a}_v,p}(1)$ between
$v$ and $w$ is $O(|v-w|(\log p)p^{-7/4})$. The finitely many
other factors are Lipschitz by \eqref{eq:unitclass} and
\eqref{eq:shiftclass}, since their local series and the series
of derivatives converge uniformly. Telescoping the products gives
the asserted Lipschitz bound. Compactness gives a positive
uniform lower bound.

At $v=1$ the measure is additive Haar measure. For a shift,
$\Delta_{Q,1}(m)=1/m$, so $\mathfrak{a}_1(m)=h_j(m)$ and
\[
 \sum_{m\ge1}\frac{g_j(m)}{m^s}
 =\zeta(s)D_{\mathfrak{a}_1}(s)\qquad(\Re s>1).
\]
Since $D_{\mathfrak{a}_1}$ is holomorphic at $1$, this proves
\eqref{eq:shiftres}.
\end{proof}

\section{Truncation at polynomial cutoffs}\label{sec:shift}

We reduce the congruence conditions to reduced residue classes
and then expand the coprimality condition by M\"obius inversion.
For a squarefree integer $t$ this leaves a signed sum over moduli
divisible by $t$. Its factor $1/t$ in Lemma~\ref{lem:restricted}
will make the error in the local ratio estimate summable.

\subsection{The progression estimate}
For a polynomial in the first case of Theorem~\ref{th:trunc} set
$H=1$ and $b_1(q)=b(q)$. For $Q=X+h$ set $H=h$ and, for $e\mid H$,
\[
 b_e(q)=h_j(eq)\one_{(q,h/e)=1}.
\]
The definitions agree for $Q=X+1$. The weights $b_e$ need not
be multiplicative. We reserve $\mathfrak b_R$ for the multiplicative
weight of Lemma~\ref{lem:analytic}. In both cases \eqref{eq:coeffbounds} gives
$|b_e(q)|\ll_H\tau(q)^J$ for some fixed $J$. Define
\[
 \mathcal M(D)=\sum_{e\mid H}\ \sum_{q\le D/e}
       \frac{b_e(q)}{\varphi(q)}
       \frac{\Psi_q(x/e,y)}{\Psi(x,y)}.
\]
Here and below a sum over positive integers with upper limit less
than one is empty.

\begin{lemma}\label{lem:progression}
For every fixed $M>0$ one has
\begin{equation}\label{eq:BVtrunc}
 \frac{T_{j,f,Q}(x,y;D)}{\Psi(x,y)}
   =\mathcal M(D)+O((\log x)^{-M})
\end{equation}
throughout the ranges of Theorem~\ref{th:trunc} and
Corollary~\ref{cor:beyond}, on choosing $C$ sufficiently large
in terms of $M$ and the fixed data.
\end{lemma}

\begin{proof}
In the first case of the theorem, interchange the sums in
\eqref{eq:trdef}. For $d\le D$ the inner count is
\[
 \sum_{\substack{a\bmod d\\Q(a)\equiv0\pmod d}}
    \Psi(x,y;a,d)
 =\rho_Q(d)\frac{\Psi_d(x,y)}{\varphi(d)}
    +O(\rho_Q(d)\Delta_d(x,y)).
\]
Here $Q(0)=\pm1$ implies $(a,d)=1$ for every root. The bound for
$|b(d)|$ and Lemma~\ref{lem:BV} give \eqref{eq:BVtrunc}.

For a shift, put $e=(d,h)$ and $q=d/e$. Then $e\mid h$ and
$(q,h/e)=1$, and conversely these conditions give $(eq,h)=e$.
All divisors of $h$ are $y$-friable for large $x$. Dividing the
congruence by $e$ therefore gives
\[
 \Psi(x,y;-h,d)=\Psi(x/e,y;-h/e,q).
\]
For any $0<\theta<1$, $D\le x^\theta$ implies
$D/e\le(x/e)^\theta$. Apply Lemma~\ref{lem:BV} at $X=x/e$ for
each $e\mid h$, using $\min(y,X)$ in place of $y$ if necessary.
This proves the assertion for $D\le x^{1/2-\varepsilon}$.

For the larger range put $a=-h/e$, $T=D/e$ and, when $(q,a)=1$,
\[
 E_q=\left|\Psi(X,y;a,q)-\frac{\Psi_q(X,y)}{\varphi(q)}\right|.
\]
For each fixed $A_0>0$, Pascadi \cite[Theorem~1.5]{PascadiNew} gives
\[
 \sum_{\substack{q\le T\\(q,a)=1}} E_q
 \ll\Psi(X,y)(\log X)^{-A_0}
\]
for $T\le X^{5/8-\varepsilon}$ and
$(\log X)^{C'}\le y\le X^{1/C'}$, with $C'$ depending on
$a,A_0,\varepsilon$. The finitely many choices of $e$ permit a
common $C$ strictly larger than all these $C'$, so that the
asserted range in $y$ lies in the required ranges for large $x$.
To insert the divisor weights, use \eqref{eq:divisorbound} for
the polynomial $n\mapsto n+h/e$. This gives
\begin{align*}
 \sum_{\substack{q\le T\\(q,a)=1}}\!\!|b_e(q)|^2 E_q
 &\ll_H \sum_{n\in\mathcal S(X,y)}\ \sum_{q\mid n+h/e}\tau(q)^{2J}
   +\Psi(X,y)\sum_{q\le T}\frac{\tau(q)^{2J}}{\varphi(q)}\\
 &\ll \sum_{n\in\mathcal S(X,y)}\tau(n+h/e)^{2J+1}
   +\Psi(X,y)(\log X)^{K_0}\\
 &\ll \Psi(X,y)(\log X)^{K_0}
\end{align*}
for a sufficiently large fixed $K_0$. The second sum in the first
line is bounded using its Euler product. By Cauchy--Schwarz,
\[
 \begin{aligned}
 \sum_{\substack{q\le T\\(q,a)=1}} |b_e(q)| E_q
 &\le\left(\sum_{\substack{q\le T\\(q,a)=1}} |b_e(q)|^2 E_q\right)^{1/2}
     \left(\sum_{\substack{q\le T\\(q,a)=1}} E_q\right)^{1/2}\\
 &\ll\Psi(X,y)(\log X)^{(K_0-A_0)/2}.
 \end{aligned}
\]
Choose $A_0>K_0+2M$ and then increase $C$ to satisfy both estimates.
Summing over $e\mid h$ proves \eqref{eq:BVtrunc}.
The same argument with \cite[Theorem~1.1]{Pascadi} gives the
published exponent $66/107$.
\end{proof}

\subsection{A signed sum over multiples}
\begin{lemma}\label{lem:restricted}
There is a fixed $K\ge1$ such that for every squarefree integer
$t\ge1$, every $e\mid H$ and every $Z\ge1$,
\begin{equation}\label{eq:W}
 W_{e,t}(Z):=
 \sum_{\substack{q\le Z\\t\mid q}}\frac{b_e(q)}{\varphi(q)}
 \ll_H\frac{K^{\omega(t)}}{t}.
\end{equation}
\end{lemma}
\begin{proof}
Write $R=tH$ and let $\mathcal U_R$ be the set of positive integers
all of whose prime factors divide $R$. Every $q$ can be written
uniquely as $q=am$ with $a\in\mathcal U_R$ and $(m,R)=1$.
Since $e\mid H$ and $(ea,m)=1$, we have $b_e(am)=b_e(a)b(m)$
with $b$ as in Section~\ref{sec:trunc}, including when $h_j(e)=0$.
Also $t\mid q$ is equivalent to $t\mid a$. Hence
\[
 W_{e,t}(Z)=
 \sum_{\substack{a\le Z\\a\in\mathcal U_R\\t\mid a}}
   \frac{b_e(a)}{\varphi(a)}
   \sum_{\substack{m\le Z/a\\(m,R)=1}}\frac{b(m)}{\varphi(m)} .
\]
By \eqref{eq:harmonicR} the inner sum is $O(K_1^{\omega(R)})$.
We now take absolute values in the outer sum. Since $t$ is squarefree,
\begin{align*}
 \sum_{\substack{a\in\mathcal U_R\\t\mid a}}
          \frac{|b_e(a)|}{\varphi(a)}
 &\ll_H
 \prod_{p\mid t}\left(\sum_{\nu\ge1}
                   \frac{(\nu+1)^J}{\varphi(p^\nu)}\right)
 \prod_{\substack{p\mid H\\p\nmid t}}\left(1+
       \sum_{\nu\ge1}\frac{(\nu+1)^J}{\varphi(p^\nu)}\right)\\
 &\ll_H \frac{K_2^{\omega(t)}}{t}.
\end{align*}
Indeed each sum with $\nu\ge1$ is $O_J(1/p)$, including at
primes dividing both $t$ and $H$. As $\omega(R)\le\omega(t)+\omega(H)$,
the claim follows with $K=K_1K_2$ after enlarging $K_2$.
\end{proof}

\subsection{Averaging the coprimality condition}
Let $R_x(d)=\Psi(x/d,y)/\Psi(x,y)$ for integers $d\ge1$.
We use the following two estimates, with $\alpha=\alpha(x,y)$,
\begin{align}
 R_x(d)&\ll d^{-\alpha} &&(d\ge1),\label{eq:ratio-upper}\\
 R_x(d)&=d^{-\alpha}
       \left(1+O\!\left(\frac{\log d}{\log x}\right)\right)
            &&(1\le d\le y).\label{eq:ratio-sharp}
\end{align}
The first is \cite[Lemma~3.2]{DrapShao}. The second is
Gorodetsky's estimate \cite[Corollary~1.1, (2)]{Gorodetsky},
with the case $d=1$ immediate.

\begin{proof}[Proof of Theorem~\ref{th:trunc} and Corollary~\ref{cor:beyond}]
Choose $C$ for Lemma~\ref{lem:progression} with $M=2$, for
\eqref{eq:alpharange}, and so that $C\ge2$. By M\"obius inversion
\[
 \Psi_q(x/e,y)=
 \sum_{\substack{t\mid q\\P^+(t)\le y}}\mu(t)\Psi(x/(et),y).
\]
Interchanging finite sums gives
\begin{equation}\label{eq:invert}
 \mathcal M(D)=\sum_{e\mid H}
 \sum_{\substack{t\le D/e,\ \mu^2(t)=1\\P^+(t)\le y}}
     \mu(t) W_{e,t}(D/e) R_x(et).
\end{equation}
We replace $R_x(et)$ by $(et)^{-\alpha}$. When $et\le y$,
\eqref{eq:W} and \eqref{eq:ratio-sharp} bound the total error by
\begin{align*}
 &\ll_H \frac1{\log x}\sum_{e\mid H} e^{-\alpha}
       \sum_{t\le y/e}\frac{K^{\omega(t)}\log(et)}{t^{1+\alpha}}\\
 &\ll_H \frac1{\log x}
       \sum_{t\ge1}\frac{K^{\omega(t)}\log(2t)}{t^{7/4}}
 \ll_H\frac1{\log x}.
\end{align*}
For $et>y$, use \eqref{eq:ratio-upper} and the same bound
\eqref{eq:W}. Both the original and replacement sums over this
range are dominated, even after removing the friability restriction
on $t$ from the replacement, by
\[
 \ll_H\sum_{e\mid H}\sum_{t>y/e}\frac{K^{\omega(t)}}{t^{7/4}}
 \ll_H y^{-1/2}\sum_{t\ge1}\frac{K^{\omega(t)}}{t^{5/4}}
 \ll_H\frac1{\log x}.
\]
The series converge by the Euler product for
$\sum_{t\ge1}K^{\omega(t)}t^{-\sigma}$ when $\sigma>1$.
Every newly included $t$ with $P^+(t)>y$ satisfies $et>y$.

Expanding $W_{e,t}$ in the resulting finite sum and using
$\sum_{t\mid q}\mu(t)t^{-\alpha}=\prod_{p\mid q}(1-p^{-\alpha})$
now gives
\begin{equation}\label{eq:model}
 \mathcal M(D)=\sum_{e\mid H}e^{-\alpha}\sum_{q\le D/e}
 \frac{b_e(q)}{\varphi(q)}\prod_{p\mid q}(1-p^{-\alpha})
 +O_H(1/\log x).
\end{equation}
For $Q(0)=\pm1$ in the first case of the theorem, the double
sum is $\sum_{d\le D}h_j(d)\Delta_{Q,\alpha}(d)$ by
\eqref{eq:unitclass}. For $Q=X+h$, each $d$ occurs in the unique
pair $e=(d,h)$, $q=d/e$ with $(q,h/e)=1$. At $p^\nu\Vert d$ the
local weight apart from $h_j(p^\nu)$ is
\[
 \begin{cases}
 p^{-\alpha\nu},&\nu\le s_p,\\
 p^{-\alpha s_p}(1-p^{-\alpha})/\varphi(p^{\nu-s_p}),
    &\nu>s_p.
 \end{cases}
\]
Thus \eqref{eq:shiftclass} gives the same model sum. Combining
\eqref{eq:BVtrunc}, \eqref{eq:model} and
Proposition~\ref{prop:constant} proves both assertions.
\end{proof}

\section{Affine moments in the dense range}\label{sec:dense}
Throughout this section we assume the hypotheses of
Theorem~\ref{th:dense}. Write $G=G_{q,j,r}$ and $\kappa=\kappa_q$.
The bound \eqref{eq:ram} gives $G(p^\nu)\le(q\nu+1)^{2jr}$.
In particular, $G(n)\ll_\varepsilon n^\varepsilon$ for every
$\varepsilon>0$.

\subsection{The unrestricted sum}
For a Dirichlet character $\xi$ modulo $A$, define
\[
 D_\xi(s)=\sum_{n\ge1}G(n)\xi(n)n^{-s}\qquad(\Re s>1).
\]
Let $b_m=b_m(j,q,r)$ be the multiplicities in \eqref{eq:abschar}
with $e=q$. At each $p\nmid AN$, that identity matches the coefficient
of $p^{-s}$ in the Euler factors of
\begin{equation}\label{eq:twist}
 D_\xi(s)=L(s,\xi)^\kappa
 \prod_{\substack{2\le m\le 2rjq\\m\ \mathrm{even}}}
 L\bigl(s,\Sym^m f\otimes(\chi^{-m/2}\xi)\bigr)^{b_m}
 \mathcal R_\xi(s).
\end{equation}
Here $L(s,\xi)$ is the Dirichlet $L$-function modulo $A$, and each
automorphic twist uses the primitive character inducing the indicated
product. At every prime define the factor of $\mathcal R_\xi(s)$
by multiplying $\sum_{\nu\ge0}G(p^\nu)\xi(p^\nu)p^{-\nu s}$ by
the inverse local factors of all the $L$-functions on the right,
with the indicated multiplicities. These inverses are polynomials in
$p^{-s}$. For $\sigma=\Re s\ge1/2+\eta$ with $\eta>0$, the factor
at $p\nmid AN$ is $1+O_\eta(p^{-2\sigma})$ by the prime-power bound
and the cancellation of the linear term. The finitely many factors
at $p\mid AN$ are holomorphic for $\sigma>0$ and bounded on
$\sigma\ge1/2+\eta$. Thus $\mathcal R_\xi$ is holomorphic for
$\sigma>1/2$ and bounded on every such closed half-plane.

The positive symmetric powers in \eqref{eq:twist} are cuspidal
by \cite[Theorem~A]{NT}, and twisting preserves cuspidality.
By the analytic facts in Section~\ref{sec:prime}, their standard
$L$-functions are entire, have polynomial growth on fixed vertical
strips and are nonzero at $1$. Hence $D_\xi$ is holomorphic for
$\sigma>1/2$ whenever $\xi$ is nonprincipal. For the principal
character $\xi_0$ we have
\[
 D_{\xi_0}=D_A,\qquad L(s,\xi_0)=\zeta(s)\prod_{p\mid A}(1-p^{-s}).
\]
At $s=1$ every local series of $D_A$ is positive and all inverse
local factors used to define $\mathcal R_{\xi_0}$ are nonzero.
Indeed, each inverse local factor is a product of terms
$1-\beta p^{-s}$ with $|\beta|\le1$, also at $p\mid AN$.
For the symmetric powers this follows from the argument for
\eqref{eq:ram}, applied after the unitary twist. An omitted
Dirichlet factor has inverse one.
Absolute convergence therefore gives $\mathcal R_{\xi_0}(1)\ne0$.
It follows that $D_A$ has a pole of exact order $\kappa$ at $1$.
Its leading Laurent coefficient is positive since $D_A(s)>0$ for
real $s>1$.

Character orthogonality gives
\[
 F_B(s)=\sum_{\substack{n\ge1\\n\equiv B\pmod A}}\frac{G(n)}{n^s}
 =\frac1{\varphi(A)}\sum_{\xi\bmod A}\overline{\xi(B)}D_\xi(s)
 \qquad(\Re s>1).
\]
For $0<\Delta<1/2$ choose a smooth function $V_\Delta$ equal to
one on $[0,1]$ and zero on $[1+\Delta,\infty)$, with
$0\le V_\Delta\le1$ and $V_\Delta^{(h)}\ll_h\Delta^{-h}$.
Integrating by parts gives, uniformly on $3/4\le\Re s\le2$,
\[
 \widehat V_\Delta(s)=\int_0^\infty V_\Delta(t)t^{s-1}\,dt
 \ll_J\frac{\min\{1,(\Delta(1+|\Im s|))^{-J}\}}{1+|\Im s|}
 \qquad(J\ge1).
\]
Mellin inversion and a contour shift from $\Re s=2$ to $\Re s=3/4$
therefore give, for some fixed $M\ge1$,
\[
 \sum_{\substack{n\ge1\\n\equiv B\pmod A}}G(n)V_\Delta(n/X)
 =\Res_{s=1}\{X^sF_B(s)\widehat V_\Delta(s)\}
  +O(X^{3/4}\Delta^{-M}).
\]
Indeed, we can take $J$ larger than the polynomial growth exponent
of $F_B$ on the strip away from the pole. In a fixed neighbourhood
of $1$ the difference $\widehat V_\Delta(s)-1/s$ and each of its
first $\kappa-1$ derivatives are $O(\Delta)$ by integration over
$[1,1+\Delta]$. Replacing $\widehat V_\Delta(s)$ by $1/s$ in the
residue costs $O(\Delta X(\log X)^{\kappa-1})$. Removing the
smoothing costs $O_\varepsilon((\Delta X+1)X^\varepsilon)$.
Take $c=1/(8(M+1))$, $\Delta=X^{-c}$ and $\varepsilon=c/4$.
The shifted integral has exponent $3/4+cM<7/8$, and the other
errors are $O(X^{1-3c/4}+X^{1-c}(\log X)^{\kappa-1})$. Hence
with $\delta=c/2$ we have
\begin{equation}\label{eq:unrestrictedquantitative}
 \sum_{\substack{n\le X\\ n\equiv B\pmod A}}G(n)
 =\frac1{\varphi(A)}\Res_{s=1}\left\{\frac{X^s D_A(s)}s\right\}
  +O(X^{1-\delta}).
\end{equation}
Put $X=Ax+B$ and discard the finitely many terms with $n\le B$.
Replacing $Ax+B$ by $Ax$ in the residue changes it by
$O((\log x)^{\kappa-1})$. We obtain
\begin{equation}\label{eq:denseall}
 \sum_{n\le x}G(An+B)=x\mathcal P_A(\log x)+O(x^{1-\delta}),
\end{equation}
where $\mathcal P_A$ is given by \eqref{eq:densepolynomial}.
The Laurent coefficients of $D_A$ at $1$ are real. Expanding
$e^{(s-1)t}$ gives degree $\kappa-1$ and leading coefficient $c_A$.

\subsection{A uniform estimate over primes}
Let $1\le m\le\sqrt x$, $\sqrt x/2\le T\le x$ and
$T^{1/2}\le H\le T$. We show that for a fixed $C_2>0$,
\begin{equation}\label{eq:primeaffine}
 \sum_{T<p\le T+H}G(Amp+B)
 \ll H(\log T)^{\kappa-2}\prod_{\ell\mid m}(1+C_2/\ell),
\end{equation}
where $\ell$ denotes a prime. Put
\[
 d_m=(Am,B),\qquad L_m(X)=u_m X+v_m,\qquad
 u_m=Am/d_m,\quad v_m=B/d_m.
\]
The polynomial $L_m$ is primitive and $d_m\mid B$. Define a
multiplicative function $\widetilde G$ with $\widetilde G(1)=1$,
equal to $G$ on powers of primes outside $B$, and set
\[
 \widetilde G(\ell^\nu)=
 \max\bigl(\{1\}\cup
 \{G(\ell^{\nu+a}):0\le a\le\ord_\ell B\}\bigr)
 \quad(\ell\mid B,\ \nu\ge1).
\]
Then $G(d_m n)\ll_B\widetilde G(n)$ uniformly in $m,n$, since
the primes dividing $d_m$ but absent from $n$ contribute a bounded
factor. Also $\widetilde G(\ell^\nu)\ll(\nu+1)^{2jr}$ uniformly.

Write $P^-(n)$ for the least prime factor of $n>1$, with
$P^-(1)=\infty$. On $T<n\le T+H\le2T$ the condition $P^-(n)>T$
is equivalent to primality for large $T$. Apply the corrected
upper bound of Henriot \cite[New Theorem 5]{HenriotErr} to $X$ and
$L_m(X)$ with
\[
 F_T(a,b)=\one_{P^-(a)>T}\widetilde G(b).
\]
This function is multiplicative on pairs whose respective products
are coprime. Uniformly in $T$, it satisfies
$F_T(a,b)\ll_\varepsilon(ab)^\varepsilon$ for every $\varepsilon>0$
and $F_T(\ell^a,\ell^b)\le C_3^{a+b}$ for some fixed $C_3\ge1$.
These bounds give the required growth conditions by multiplicativity.
The product $XL_m(X)$ has degree two and coefficient norm
$\ll m+1\ll T$. Thus we may take the interval and height exponents
equal to $1/3$ and $1/2$, respectively, and the growth exponent
\[
 \varepsilon=\frac{1}{2000}<
 \frac{1/3}{50\cdot2\cdot(2+2)}=\frac{1}{1200}.
\]

For clarity, write $\rho_m(\ell)$ for the number of roots of
$XL_m(X)$ modulo $\ell$. The two irreducible factors are distinct
since $v_m>0$. In Henriot's divisor sum the product of the two
divisor variables is at most $T$, so $F_T$ forces the first variable
to be $1$. For a positive exponent $\nu$ in the second variable,
the corrected local density is
\[
 \gamma_m(\ell^\nu)=
 \frac{\#\{a\bmod\ell^{\nu+1}:\ell\nmid a,\ 
                      \ell^\nu\Vert L_m(a)\}}{\ell^{\nu+1}}.
\]
Enlarging the nonnegative divisor sum to its Euler product bounds
the left-hand side of \eqref{eq:primeaffine} by a constant times
\[
 H\prod_{2<\ell\le T}\left(1-\frac{\rho_m(\ell)}{\ell}\right)
 \prod_{\ell\le T}\left(1+\sum_{\nu\ge1}
               \widetilde G(\ell^\nu)\gamma_m(\ell^\nu)\right).
\]
If $\ell\mid u_m$, then $\ell\nmid v_m$ and $L_m$ has no root
modulo $\ell$. Otherwise $L_m$ has one root modulo each $\ell^\nu$,
so $\gamma_m(\ell^\nu)\le\ell^{-\nu}$. For $\ell\nmid B$ we have
\[
 \rho_m(\ell)=1+\one_{\ell\nmid u_m},\qquad
 \gamma_m(\ell^\nu)=\one_{\ell\nmid u_m}(1-\ell^{-1})\ell^{-\nu}.
\]
Indeed, when $\ell\nmid u_m B$ the unique root is a unit and one
of its $\ell$ lifts solves the next congruence. The factors at
$\ell\mid 2B$ are bounded independently of $m$. At every other
prime the combined factor equals
\[
 1-\frac1\ell+\one_{\ell\nmid u_m}\frac{G(\ell)-1}{\ell}
       +O(\ell^{-2}),
\]
since the terms with $\nu\ge2$ contribute $O(\ell^{-2})$ uniformly.
Mertens' theorem thus gives the upper bound
\[
 \ll\frac{H}{\log T}
 \exp\left\{\sum_{\substack{\ell\le T\\\ell\nmid u_m}}
                 \frac{G(\ell)-1}{\ell}\right\}.
\]
By \eqref{eq:noncmmean} with $R(X)=X$ and $e=q$, the sum over
all primes $\ell\le T$ is $(\kappa-1)\log\log T+O(1)$.
As $G(\ell)\ge0$ and $u_m\mid Am$, the exponential increases by
at most $\prod_{\ell\mid Am}\exp(1/\ell)$ upon omitting the
primes dividing $u_m$. This proves \eqref{eq:primeaffine}.

\begin{proof}[Proof of Theorem~\ref{th:dense}]
For $\sqrt x\le y\le x$, each $n\le x$ with $P^+(n)>y$ has a
unique expression $n=mp$ with $p>y$ prime. Hence the contribution
omitted from \eqref{eq:denseall} is
\[
 E(x,y)=\sum_{m\le x/y}\ \sum_{y<p\le x/m}G(Amp+B).
\]
First suppose that $y\le x/2$. Cover each nonempty prime interval
by successive dyadic intervals $(T,2T]$ starting from the upper
endpoint $x/m$ and stopping when $T\le y$. Here $T\ge y/2$ and
$\log T\asymp\log x$. By \eqref{eq:primeaffine} with $H=T$,
\[
 E(x,y)\ll x(\log x)^{\kappa-2}
 \sum_{m\le x/y}\frac1m\prod_{\ell\mid m}(1+C_2/\ell).
\]
Expanding the finite Euler product over the primes dividing $m$,
we obtain for $M\ge2$
\[
 \sum_{m\le M}\frac1m\prod_{\ell\mid m}(1+C_2/\ell)
 =\sum_{d\le M}\frac{\mu^2(d)C_2^{\omega(d)}}{d^2}
        \sum_{a\le M/d}\frac1a
 \ll\log M
\]
by convergence of $\prod_\ell(1+C_2/\ell^2)$. Taking $M=x/y$
gives $E(x,y)\ll x(\log x)^{\kappa-2}\log(x/y)$.

If $x/2<y\le x$, only $m=1$ contributes. When $x-y\ge\sqrt x$,
apply \eqref{eq:primeaffine} directly with $T=y$ and $H=x-y$.
This gives
\[
 E(x,y)\ll(x-y)(\log x)^{\kappa-2}
       \le x(\log x)^{\kappa-2}\log(x/y).
\]
For $x-y<\sqrt x$ the pointwise bound for $G$ gives
$E(x,y)\ll_\varepsilon x^{1/2+\varepsilon}$, which is
$O(x^{1-\delta})$ on taking $\varepsilon=1/8$.
Subtracting $E(x,y)$ from \eqref{eq:denseall} proves
\eqref{eq:densequantitative}. Division by $c_Ax(\log x)^{\kappa-1}$
gives \eqref{eq:dense} when $\log(x/y)=o(\log x)$.
\end{proof}

\section{A transfer principle and full Eisenstein moments}\label{sec:eis}
\subsection{Distribution at a fixed modulus}

For an integer $m\ge1$ and a residue $b$ modulo $m$, put $g=(b,m)$.
The measure in \eqref{eq:mupv} gives
\begin{equation}\label{eq:eis-residue-mass}
 \mu_{m,v}(b)=\frac{g^{-v}}{\varphi(m/g)}
              \prod_{p\mid m/g}(1-p^{-v}).
\end{equation}
Indeed, at $p^a\Vert m$, if $\ord_p g=r<a$, the prescribed
valuation has probability $(1-p^{-v})p^{-rv}$ and the unit part
lies in one of $\varphi(p^{a-r})$ equally likely classes. If $r=a$,
the probability of the zero class is $p^{-av}$. Multiplication
gives \eqref{eq:eis-residue-mass}, including the case $m=1$.

\begin{lemma}[Joint distribution at a fixed modulus]\label{lem:eis-joint}
There is an absolute $C_0>0$ such that for each fixed integer $m\ge1$,
each residue $b$ modulo $m$ and each continuous $V:[0,1]\to\C$,
uniformly for $(\log x)^{C_0}\le y\le x$, one has
\begin{equation}\label{eq:eis-joint-new}
 \frac1{\Psi(x,y)}\sum_{\substack{n\in\fri\\ n\equiv b\pmod m}}
     V(n/x)
 =\mu_{m,\alpha}(b)\,\alpha\int_0^1 V(t)t^{\alpha-1}\,dt+o(1),
\end{equation}
where $\alpha=\alpha(x,y)$ is given by \eqref{eq:alpha}.
\end{lemma}

\begin{proof}
Write $e(t)=\exp(2\pi it)$. For a reduced fraction $a/q$ with
$0\le a<q$, set
\[
 H_{a/q}(v)=\sum_{c\bmod q}\mu_{q,v}(c)e(ac/q).
\]
Fix $a/q$ and $\xi\in\R$. For all sufficiently large $x$, every
prime dividing $q$ is at most $y$. In degree one the local sum of
\cite[(2.4)]{DrapShao} is then
\begin{align*}
 &\sum_{d_1d_2\mid q}\frac{\mu(d_2)}{(d_1d_2)^v\varphi(q/d_1)}
       \sum_{\substack{c\bmod q\\(c,q)=d_1}} e(ac/q)\\
 &\qquad=\sum_{d_1\mid q}\frac{d_1^{-v}}{\varphi(q/d_1)}
      \prod_{p\mid q/d_1}(1-p^{-v})
      \sum_{\substack{c\bmod q\\(c,q)=d_1}} e(ac/q)
 = H_{a/q}(v)
\end{align*}
by \eqref{eq:eis-residue-mass}.

We apply \cite[Theorem~2.1]{DrapShao} in degree one with $A=1$.
Choose $C_0$ large enough for this theorem and for $3/4\le\alpha\le1$
by \cite[(3.3) and the preceding sentence]{DrapShao}. The major-arc
parameter $q(1+|\xi|)$ is eventually at most $\log x$. We obtain
\[
 \frac1{\Psi(x,y)}\sum_{n\in\fri}e(an/q+\xi n/x)
 =H_{a/q}(\alpha)\,\alpha\int_0^1 e(\xi t)t^{\alpha-1}\,dt+o(1).
\]
For $a=0$, $q=1$ and $\xi<0$ we apply the theorem at $-\xi/x$
and take complex conjugates, using $H_{0/1}(\alpha)=1$.
In all other cases $a/q+\xi/x$ belongs to $[0,1]$ for large $x$.
The error is uniform in $y$, since by \cite[(2.6)]{DrapShao}
it is bounded up to a factor depending on $q,\xi$ by
\[
 \min\left\{\frac1u,\frac{\log(1+u)}{\log y}\right\}
 \ll\frac{\log\log x}{\sqrt{\log x}},
\]
as is seen by splitting at $u=\sqrt{\log x}$.

Use the identity
$\one_{n\equiv b\bmod m}=m^{-1}\sum_{r=0}^{m-1}e(-rb/m)e(rn/m)$.
For each $r$, reduce $r/m$ to $a/q$. Reduction modulo $q$ sends
$\mu_{m,v}$ to $\mu_{q,v}$ by construction, so that
$H_{a/q}(v)=\sum_{c\bmod m}\mu_{m,v}(c)e(rc/m)$.
Orthogonality now gives \eqref{eq:eis-joint-new} for $V(t)=e(\xi t)$.
The complex linear span of these functions for real $\xi$ is an
algebra containing the constants. It separates points of $[0,1]$
and is closed under conjugation since $\overline{e(\xi t)}=e(-\xi t)$.
By Stone--Weierstrass it is uniformly dense in $C([0,1],\C)$.
The average and the main term in \eqref{eq:eis-joint-new} are linear
functionals of norm at most one, uniformly in $x,y$. This proves the
assertion for every continuous $V$.
\end{proof}

\subsection{An absolutely summable divisor expansion}
The next result allows the polynomials to share factors. The
same $p$-adic variable therefore occurs in all the local weights.

\begin{theorem}[Transfer for polynomial products]\label{thm:eis-transfer}
Let $s\ge1$ be fixed. For $1\le i\le s$, let $Q_i\in\Z[X]$ be
nonconstant and positive on the positive integers, and let
$w_i:\N\to\C$ be multiplicative with $w_i(1)=1$. Suppose that
\begin{equation}\label{eq:eis-l1-assumption}
 h_i=\mu*w_i,\qquad \|h_i\|_1:=\sum_{d\ge1}|h_i(d)|<\infty.
\end{equation}
For $\mathbf Q=(Q_1,\ldots,Q_s)$ and $\mathbf w=(w_1,\ldots,w_s)$
define
\begin{equation}\label{eq:eis-mixed-density}
 \mathcal C_{\mathbf Q,\mathbf w}(v)
 =\prod_p\int_{\Z_p}\prod_{i=1}^s
    w_i\bigl(p^{\ord_p Q_i(t)}\bigr)\,d\mu_{p,v}(t)
 \qquad(3/4\le v\le1),
\end{equation}
with arbitrary values assigned to the integrand at the roots of the
$Q_i$. This product converges absolutely and uniformly on $[3/4,1]$
and defines a continuous function. For every fixed continuous
$V:[0,1]\to\C$, uniformly for $(\log x)^{C_0}\le y\le x$ with $C_0$
as in Lemma~\ref{lem:eis-joint}, we have
\begin{equation}\label{eq:eis-mixed-transfer}
 \frac1{\Psi(x,y)}\sum_{n\in\fri}V(n/x)\prod_{i=1}^s w_i(Q_i(n))
 =\mathcal C_{\mathbf Q,\mathbf w}(\alpha)\,
       \alpha\int_0^1V(t)t^{\alpha-1}\,dt+o(1).
\end{equation}
\end{theorem}

\begin{proof}
Since $w_i(n)=\sum_{d\mid n}h_i(d)$, we have $|w_i(n)|\le\|h_i\|_1$.
Expand the product on the left of \eqref{eq:eis-mixed-transfer} in
divisors $d_i\mid Q_i(n)$. The contribution of all tuples with some
$d_i>T$ is bounded in absolute value by
\[
 \|V\|_\infty\sum_{i=1}^s
   \left(\sum_{d>T}|h_i(d)|\right)\prod_{j\ne i}\|h_j\|_1.
\]
For $\mathbf d=(d_1,\ldots,d_s)$ let $m=\lcm(d_1,\ldots,d_s)$ and put
\[
 M_{\mathbf d}(v)=
 \mu_{m,v}\bigl(\{b\bmod m: Q_i(b)\equiv0\pmod{d_i}
                      \text{ for every }i\}\bigr).
\]
For fixed $T$, apply Lemma~\ref{lem:eis-joint} to each permitted
residue for each tuple with all $d_i\le T$. As $T\to\infty$ the
displayed tail tends to zero, and the factor multiplying the integral
with weight $\alpha t^{\alpha-1}$ is given at $v=\alpha$ by
\[
 \sum_{d_1,\ldots,d_s\ge1}h_1(d_1)\cdots h_s(d_s)M_{\mathbf d}(v).
\]
The series converges absolutely and uniformly in $v$ since
$0\le M_{\mathbf d}(v)\le1$. Each term is continuous by
\eqref{eq:eis-residue-mass}. The uniform tail bound also justifies
taking $x\to\infty$ first with $T$ fixed.

By the Chinese remainder theorem and multiplicativity of the $h_i$,
the series factors over primes. For a fixed $p$, integrating
\[
 \prod_{i=1}^s\sum_{a\ge0}h_i(p^a)\one_{p^a\mid Q_i(t)}
\]
against $\mu_{p,v}$ gives its local factor. Off the finite set of
roots this integrand equals the one in \eqref{eq:eis-mixed-density}.
The absolute difference of the local factor from one is at most
\[
 \prod_{i=1}^s\left(1+\sum_{a\ge1}|h_i(p^a)|\right)-1
 \ll_{\mathbf w}\sum_{i=1}^s\sum_{a\ge1}|h_i(p^a)|.
\]
The right-hand side is summable over $p$ by \eqref{eq:eis-l1-assumption},
which proves the asserted convergence and the identity.
\end{proof}

\subsection{Variation of the Eisenstein coefficients}

\begin{lemma}[Absolute summability and nonvanishing]\label{lem:eis-variation-new}
For the weight $w$ in \eqref{eq:w}, put $h=\mu*w$. Then $w$ is
multiplicative and bounded, and $\sum_{n\ge1}|h(n)|<\infty$.
For $\nu\ge1$ we have $w(p^\nu)>0$ if $\mathcal I_p\ne\varnothing$
and $w(p^\nu)=0$ otherwise. At primes $p\nmid f_1f_2$ we have
\begin{equation}\label{eq:eis-local-variation-new}
 \sup_{\nu\ge0}|w(p^\nu)-1|\ll_{\ell,j,k}p^{-\kappa},\qquad
 \sum_{\nu\ge1}|h(p^\nu)|\ll_{\ell,j,k}p^{-\kappa}.
\end{equation}
\end{lemma}

\begin{proof}
Multiplicativity follows from \eqref{eq:eis-sym-dirichlet-new}.
We have $w(p^\nu)=|c_{p,\nu}|^\ell$ by \eqref{eq:eis-normalized-local-new}.
If $\mathcal I_p=\varnothing$, this vanishes for every $\nu\ge1$,
so $\sum_{\nu\ge1}|h(p^\nu)|=1$.
Otherwise put $b=\min\mathcal I_p$. The parameter $\eta_{b,p}$ is
the unique one of largest modulus. Define $B_{p,r}$ and $d_{p,\nu}$ by
\[
 \sum_{r\ge0}B_{p,r}T^r
   =\prod_{\substack{a\in\mathcal I_p\\a>b}}
     \left(1-\frac{\eta_{a,p}}{\eta_{b,p}}T\right)^{-1},
 \qquad d_{p,\nu}=\sum_{r=0}^{\nu}B_{p,r}.
\]
Expanding the factor with index $b$ separately gives
$c_{p,\nu}=\eta_{b,p}^{\nu}d_{p,\nu}$. Put $q=p^{-\kappa}\le1/4$.
The ratios in the product have distinct moduli $q^{a-b}$, so
\[
 \sum_{r\ge1}|B_{p,r}|
 \le\prod_{a=1}^{j}(1-q^a)^{-1}-1
 \le\left(1-\sum_{a=1}^{j}q^a\right)^{-1}-1
 \le\frac{q}{1-2q}\le\frac12.
\]
Here we used $\prod_a(1-t_a)\ge1-\sum_a t_a$ for $0\le t_a\le1$.
Since $B_{p,0}=1$, it follows that
\begin{equation}\label{eq:eis-annulus-new}
 \tfrac12\le|d_{p,\nu}|\le\tfrac32 \qquad(\nu\ge0).
\end{equation}
This proves nonvanishing for every $\nu$.

If $b=0$, then $|\eta_{b,p}|=1$. The derivative of $r^\ell$ is
bounded on $[1/2,3/2]$ for every fixed $\ell>0$, including
$0<\ell<1$. Thus
\[
 \sum_{\nu\ge1}|h(p^\nu)|
 =\sum_{\nu\ge1}|w(p^\nu)-w(p^{\nu-1})|
 \ll_\ell\sum_{\nu\ge1}|B_{p,\nu}|
 \ll_\ell p^{-\kappa}.
\]
Telescoping from $w(1)=1$ gives the first bound of
\eqref{eq:eis-local-variation-new}. All $p\nmid f_1f_2$ have $b=0$.
If $b\ge1$, then $w(p^\nu)=p^{-b\kappa\ell\nu}|d_{p,\nu}|^\ell$,
so \eqref{eq:eis-annulus-new} gives
$\sum_{\nu\ge1}|h(p^\nu)|\le1+2\sum_{\nu\ge1}w(p^\nu)<\infty$.
There are only finitely many primes dividing $f_1f_2$, and
$\kappa\ge2$. Consequently
\[
 \sum_{n\ge1}|h(n)|
 =\prod_p\left(1+\sum_{\nu\ge1}|h(p^\nu)|\right)<\infty.
\]
The identity $w(n)=\sum_{d\mid n}h(d)$ gives boundedness.
\end{proof}

\subsection{Mixed moments and local obstructions}
For each $1\le i\le s$ choose an Eisenstein series $E_i$ of weight
$k_i\ge3$ as in \eqref{eq:eis-explicit-form-new}, a positive integer
$j_i$, and a real number $\ell_i>0$. Set
\[
 c_i=j_i\ell_i(k_i-1)/2,\qquad
 w_i(n)=n^{-c_i}|\lambda_{E_i,j_i}(n)|^{\ell_i}.
\]
Let $Q_i\in\Z[X]$ be nonconstant, positive on the positive integers,
of degree $d_i$ and leading coefficient $a_i>0$.
For $\mathbf E=(E_i)_{i=1}^s$ and
$\boldsymbol\ell=(\ell_i)_{i=1}^s$ write
\[
 D=\sum_{i=1}^s d_i c_i,\qquad A=\prod_{i=1}^s a_i^{c_i},\qquad
 \mathcal E_{\mathbf E,\mathbf Q,\boldsymbol\ell}(v)
   =\mathcal C_{\mathbf Q,\mathbf w}(v).
\]
The notation for $\mathcal E_{\mathbf E,\mathbf Q,\boldsymbol\ell}$
suppresses the fixed symmetric-power indices $(j_1,\ldots,j_s)$.
For each prime $p$, let $\mathcal I_{i,p}$ be the index set
$\mathcal I_p$ of \eqref{eq:eis-normalized-local-new} for $E_i,j_i$,
and put $J_p=\{i:\mathcal I_{i,p}=\varnothing\}$.

\begin{theorem}[Full mixed Eisenstein moments]\label{thm:eis-mixed-new}
Uniformly for $(\log x)^{C_0}\le y\le x$,
\begin{equation}\label{eq:eis-mixed-asymptotic-new}
 \sum_{n\in\fri}\prod_{i=1}^s|\lambda_{E_i,j_i}(Q_i(n))|^{\ell_i}
 =Ax^D\Psi(x,y)
 \left\{\frac{\alpha}{\alpha+D}
      \mathcal E_{\mathbf E,\mathbf Q,\boldsymbol\ell}(\alpha)+o(1)\right\}.
\end{equation}
The function $\mathcal E_{\mathbf E,\mathbf Q,\boldsymbol\ell}(v)$ is
bounded away from zero on $[3/4,1]$ if and only if, for each prime
$p$, there is a residue $b$ modulo $p$ such that
\begin{equation}\label{eq:eis-exact-obstruction-new}
 \prod_{i\in J_p}Q_i(b)\not\equiv0\pmod p.
\end{equation}
Only the finitely many primes with $J_p\ne\varnothing$ require a
check. If the condition fails, every summand on the left of
\eqref{eq:eis-mixed-asymptotic-new} vanishes.
\end{theorem}

\begin{proof}
Lemma~\ref{lem:eis-variation-new} supplies the hypotheses of
Theorem~\ref{thm:eis-transfer}. For $1\le n\le x$ we have, uniformly,
\[
 \frac{Q_i(n)}{a_ix^{d_i}}=(n/x)^{d_i}+O_{Q_i}(x^{-1}),
 \qquad
 \prod_{i=1}^s\frac{Q_i(n)^{c_i}}{a_i^{c_i}x^{d_i c_i}}
   =(n/x)^D+o(1).
\]
The second estimate follows by uniform continuity of the real powers
on a fixed compact interval of nonnegative numbers. Since each $w_i$
is bounded, we may use this estimate inside the normalized sum.
Apply \eqref{eq:eis-mixed-transfer} with $V(t)=t^D$ and evaluate
$\alpha\int_0^1 t^{D+\alpha-1}\,dt=\alpha/(\alpha+D)$.

At a fixed prime $p$, outside the roots of the $Q_i$, the nonnegative
integrand in \eqref{eq:eis-mixed-density} vanishes exactly when
$p\mid Q_i(t)$ for some $i\in J_p$, by Lemma~\ref{lem:eis-variation-new}.
If \eqref{eq:eis-exact-obstruction-new} fails at $p$, this makes both
the local factor and the product of coefficients at every integer
argument zero. Conversely, in a permitted residue class choose
$t_0\in\Z_p$ with $\prod_i Q_i(t_0)\ne0$. For an integer
$a>\max_i\ord_p Q_i(t_0)$, all the valuations are constant on
$t_0+p^a\Z_p$. The integrand there is a positive constant and
\eqref{eq:eis-residue-mass} bounds the mass of this class below
uniformly in $v$. Finally, \eqref{eq:eis-local-variation-new} gives
local factors $1+O(p^{-2})$ outside a finite set of primes, uniformly
in $v$. Their product over sufficiently large primes is bounded away
from zero. Combining this with the individual lower bounds proves
the criterion.
\end{proof}

The residue in \eqref{eq:eis-exact-obstruction-new} must work
simultaneously for all $i\in J_p$. To see this, take two copies
of the weight-four series with both characters equal to the
primitive quadratic character modulo $4$. Let $j_1=j_2=1$ and
$Q_1(X)=X$, $Q_2(X)=X+1$. At $2$ both index sets are empty.
Each polynomial takes odd values, so the two individual moments
have positive main terms. Since $n(n+1)$ is always even, the
mixed moment vanishes identically.

\begin{proof}[Proof of Theorem~\ref{th:eis}]
Take $s=1$ in Theorem~\ref{thm:eis-mixed-new}. The convergence
assertion follows from Theorem~\ref{thm:eis-transfer}. At level one
every $\eta_{a,p}$ is positive. More generally, if either character
has conductor one, the index $a=0$ or $a=j$ belongs to $\mathcal I_p$
at every prime, so no local obstruction occurs.
\end{proof}

\begin{corollary}[A noncuspidal modular form]\label{cor:eis-noncuspidal-new}
Let $F$ be a noncuspidal modular form of even weight $k\ge4$ on
$\SL_2(\Z)$. Write $F=bE_k^\circ+F_0$ with $b\ne0$ and $F_0$
cuspidal. For $F(z)=\sum_{n\ge0}a_F(n)e^{2\pi inz}$ put
$\lambda_F(n)=a_F(n)n^{-(k-1)/2}$ for $n\ge1$, and use the same
convention for $F_0$. For every real $\ell>0$, uniformly for
$(\log x)^{C_0}\le y\le x$, the absolute $\ell$th moment of
$\lambda_F(Q(n))$ over $\fri$ is asymptotic to $|b|^\ell$ times
the main term of \eqref{eq:eis} for $E=E_k^\circ$ and $j=1$.
For positive integers $\ell$ the sum of $\lambda_F(Q(n))^\ell$ is
asymptotic to $b^\ell$ times the same main term.
\end{corollary}

\begin{proof}
The decomposition follows by matching constant terms at the unique
cusp. Write $\kappa=k-1$ and $c=\ell\kappa/2$. Expanding $F_0$ in an
eigenbasis and using Deligne's bound \cite{Deligne} gives
$\lambda_{F_0}(m)\ll_{\varepsilon,F}m^\varepsilon$. Also
\[
 \lambda_{E_k^\circ,1}(m)=m^{\kappa/2}\sigma_{-\kappa}(m),\qquad
 1\le\sigma_{-\kappa}(m)\le\zeta(\kappa).
\]
Take $0<\varepsilon<\kappa/2$. After division by
$b\lambda_{E_k^\circ,1}(m)$ the cusp contribution is
$O_{\varepsilon,F}(m^{\varepsilon-\kappa/2})$. Since
$|1+z|^\ell=1+O_\ell(|z|)$ for $|z|\le1/2$, we obtain
\[
 \left||\lambda_F(m)|^\ell
      -|b|^\ell|\lambda_{E_k^\circ,1}(m)|^\ell\right|
 \ll_{\varepsilon,F,\ell}m^{c-\kappa/2+\varepsilon},
\]
enlarging the constant for the finitely many small $m$.
For integral $\ell$ the binomial identity gives the same bound for
the difference of the corresponding powers. Summing at $m=Q(n)$
gives a total error
\[
 \ll\Psi(x,y)x^{d_Q\max(c-\kappa/2+\varepsilon,0)}
   =o\bigl(x^{d_Qc}\Psi(x,y)\bigr).
\]
Theorem~\ref{th:eis} and the uniform lower bound for the level-one
constant now give both assertions.
\end{proof}

\subsection{Two explicit constants}
Take $E=E_k^\circ$ and $j=\ell=1$. Then
$w(n)=\sigma_{-\kappa}(n)$ and $(\mu*w)(n)=n^{-\kappa}$.
For $Q(X)=X$, summing first over the valuation gives
\[
 \mathcal E_X(v)
 =\prod_p\left((1-p^{-v})\sum_{\nu\ge0}
         \sigma_{-\kappa}(p^\nu)p^{-\nu v}\right)
 =\prod_p(1-p^{-v-\kappa})^{-1}=\zeta(v+\kappa).
\]
For $Q(X)=X+1$, the class $-1\bmod p^\nu$ is a unit class.
Expanding $w$ in divisors and using \eqref{eq:eis-residue-mass} gives
\begin{align*}
 \mathcal E_{X+1}(v)
 &=\prod_p\left(1+(1-p^{-v})
         \sum_{\nu\ge1}\frac{p^{-\nu\kappa}}{\varphi(p^\nu)}\right)\\
 &=\prod_p\left(1+\frac{1-p^{-v}}{1-p^{-1}}
                       \frac1{p^{\kappa+1}-1}\right).
\end{align*}
Both constants equal $\zeta(k)$ at $v=1$, when $\mu_{p,1}$ is
additive Haar measure and hence translation invariant.

\section{Polynomial cutoffs and the complementary divisor sum}\label{sec:cutoff}

\subsection{A cutoff on the polynomial value}
Let $Q$ have degree $d$ and leading coefficient $a>0$. Write
$Z=(X/a)^{1/d}$. Since $Q$ is eventually increasing and
$Q(t)=at^d+O_Q(t^{d-1})$, for large $X$ the positive integers
satisfying $Q(n)\le X$ form an initial interval with endpoint
$N_Q(X)=Z+O_Q(1)$. Thus an exact change of cutoff is obtained by
taking $x=N_Q(X)$ and replacing $y$ by $\min(y,N_Q(X))$, whenever
these parameters lie in the range of the result being used.

For the Eisenstein weight of Theorem~\ref{th:eis}, boundedness of $w$
in \eqref{eq:w} shows that replacing the endpoint by $Z$ changes
the sum by $O(X^c)$. Write $y_*=\min(y,Z)$ and
$\alpha_*=\alpha(Z,y_*)$. Applying the theorem at $Z$ gives
\[
 \sum_{\substack{n\in\N,\ Q(n)\le X\\P^+(n)\le y}}
       |\lambda_{E,j}(Q(n))|^\ell
 =X^c\Psi(Z,y_*)\left\{\frac{\alpha_*}{\alpha_*+dc}
                      \mathcal E_Q(\alpha_*)+o(1)\right\},
\]
provided $y_*\ge(\log Z)^{C_0}$. The endpoint error is negligible
since $\Psi(Z,y_*)\to\infty$. For the cuspidal weights in this
paper, \eqref{eq:ram} bounds the change over $O_Q(1)$ integers by
$O_\epsilon(Z^\epsilon)$ for every $\epsilon>0$. For the truncated
divisor expansion, the same bound follows from \eqref{eq:coeffbounds}
by keeping $D$ fixed during the comparison and bounding the divisor
sum by a fixed power of $\tau(Q(n))$.

\subsection{The size of the absolute harmonic sum}
We return to the hypotheses of Theorem~\ref{th:trunc}. The following
calculation quantifies the loss from taking absolute values before
summing over the moduli. It also shows why a mean-value theorem
requiring an absolutely convergent divisor expansion cannot directly
supply the full shifted moment.

\begin{proposition}\label{prop:absolute}
For fixed $j\ge1$ put
\[
 \gamma_j=\frac2\pi\int_0^\pi
          |\sin(j\theta)\sin((j+2)\theta)|\,d\theta .
\]
Then $0<\gamma_j<1$ and, as $Z\to\infty$,
\begin{equation}\label{eq:absoluteprime}
 \sum_{p\le Z}\frac{\rho_Q(p)|h_j(p)|}{p}
   =(\gamma_j+o(1))\log\log Z .
\end{equation}
For the absolute harmonic sum we have
\begin{equation}\label{eq:strict}
 \sum_{m\le Z}\frac{\rho_Q(m)|h_j(m)|}{\varphi(m)}
   =(\log Z)^{\gamma_j+o(1)}.
\end{equation}
\end{proposition}
\begin{proof}
For $z=e^{i\theta}$ we have
$U_j(z)=\sin((j+1)\theta)/\sin\theta$, with continuous extension at
the endpoints. Hence
\[
 (U_j(z)^2-1)\sin^2\theta
  =\sin(j\theta)\sin((j+2)\theta).
\]
The absolute value $|U_j(z)^2-1|$ is a continuous function of
$\cos^2\theta$. Approximate it uniformly from above and below by
polynomials in $\cos^2\theta$ whose difference is at most $\eta$.
Each polynomial is a finite linear combination of the $U_{2m}(z)$.
Its $U_0$ coefficient is its integral against
$(2/\pi)\sin^2\theta\,d\theta$ on $[0,\pi]$ by orthogonality.
Using \eqref{eq:rootmean}, \eqref{eq:rootU} and \eqref{eq:hjprime}
for each fixed approximation and then letting $\eta\to0$ gives
\eqref{eq:absoluteprime}. Positivity is immediate. Cauchy--Schwarz
is strict because $|\sin(j\theta)|$ and $|\sin((j+2)\theta)|$
are not proportional, and both have squared integral $\pi/2$.
This proves $\gamma_j<1$.

To pass from primes to all integers, put
$a(m)=\rho_Q(m)|h_j(m)|/\varphi(m)$. The function $a$ is
nonnegative and multiplicative. By \eqref{eq:coeffbounds},
$a(p)\ll 1/p$ and $\sum_{\nu\ge2}a(p^\nu)\ll 1/p^2$.
Consequently
\[
 \sum_{m\le Z}a(m)
 \le\prod_{p\le Z}\Bigl(1+\sum_{\nu\ge1}a(p^\nu)\Bigr)
 \ll\exp\Bigl(\sum_{p\le Z}a(p)\Bigr).
\]

For the reverse bound let $z=Z^\theta$, with a small fixed
$0<\theta<1$, and put
\[
 P(z)=\prod_{p\le z}p,\qquad
 A(z)=\sum_{d\mid P(z)}a(d)=\prod_{p\le z}(1+a(p)).
\]
Writing $\log d=\sum_{p\mid d}\log p$ for $d\mid P(z)$ gives
\[
 \begin{aligned}
 \sum_{\substack{d\mid P(z)\\ d>Z}}a(d)
 &\le\frac{1}{\log Z}\sum_{d\mid P(z)}a(d)\log d\\
 &=\frac{A(z)}{\log Z}\sum_{p\le z}\frac{a(p)\log p}{1+a(p)}
 \ll \theta A(z),
 \end{aligned}
\]
since $\sum_{p\le z}(\log p)/p\ll\log z$. Choose $\theta$ so
that the last bound is at most $A(z)/2$. Then
$\sum_{m\le Z}a(m)\ge A(z)/2$. The bound $a(p)\ll1/p$ gives
\[
 \log A(z)=\sum_{p\le z}a(p)+O(1)
          =\sum_{p\le Z}a(p)+O_\theta(1),
\]
where the second equality uses Mertens' estimate. We conclude that
\[
 \sum_{m\le Z}a(m)\asymp
 \exp\Bigl(\sum_{p\le Z}a(p)\Bigr).
\]
Changing $1/(p-1)$ to $1/p$ costs $O(1)$ in the exponent, so
\eqref{eq:strict} follows from \eqref{eq:absoluteprime}.
\end{proof}

For $j=1$ the sign changes at $\pi/3$ and $2\pi/3$ give
\[
 \gamma_1=\frac8\pi\int_0^{\pi/3}
       (4\cos^2\theta-1)\sin^2\theta\,d\theta
     =\frac{3\sqrt3}{2\pi}.
\]
An explicit polynomial majorant is
\[
 P_m(t)=\sum_{a=0}^m\left|\frac{4a}{m}-1\right|
           \binom ma t^a(1-t)^{m-a},\qquad 0\le t\le1 .
\]
For a binomial random variable $Y$ with parameters $m,t$, this is
$\mathbb E|4Y/m-1|$. Convexity and the variance of $Y$ give
$0\le P_m(t)-|4t-1|\le2/\sqrt m$. Writing
$\mathrm B(a,b)=\int_0^1 t^{a-1}(1-t)^{b-1}\,dt$, the constant
coefficient in the $U_{2r}$ expansion of $P_m(\cos^2\theta)$ is
\[
 a_m=\frac2\pi\sum_{a=0}^m\left|\frac{4a}{m}-1\right|\binom ma
                \mathrm B(a+\tfrac12,m-a+\tfrac32).
\]
For example $a_8=15015/16384$ and
$a_{16}=939495375/1073741824<7/8$.

\subsection{The full sparse cuspidal moment}
For $N=1$ and $j=1$ the Hecke relation
$\lambda_f(p^\nu)^2=\sum_{a=0}^\nu\lambda_f(p^{2a})$
gives $h_1(d)=\lambda_f(d^2)$ by multiplicativity. For $Q=X+1$,
equation \eqref{eq:shiftres} and Remark~\ref{rem:denseordinary}
give $\mathcal C_{1,f,X+1}(1)=L(1,\Sym^2 f)/\zeta(2)$.
In this setting
\begin{equation}\label{eq:remainder}
 \sum_{n\in\fri}|\lambda_f(n+1)|^2
 =T_{1,f,X+1}(x,y;D)
    +\sum_{n\in\fri}\sum_{\substack{d\mid n+1\\d>D}}\lambda_f(d^2).
\end{equation}
Fix $0<\varepsilon<5/8$ and take
$y=\exp\{(\log\log x)^2\}$ and $D=x^{5/8-\varepsilon}$.
Corollary~\ref{cor:beyond} and \eqref{eq:alpharange} yield
\[
 T_{1,f,X+1}(x,y;D)
 =\Psi(x,y)\left\{\frac{L(1,\Sym^2 f)}{\zeta(2)}
         +O\!\left(\frac1{\log\log x}\right)\right\}.
\]
The full moment has the same leading asymptotic if and only if the
last sum in \eqref{eq:remainder} is $o(\Psi(x,y))$. That sum
includes moduli beyond the available level of distribution.

Drappeau's theorem \cite[Theorem~1]{Drap} concerns the shift $n-1$.
An analogue for $n+1$ with the same summability hypothesis would
require $\sum_{d\ge1}|h_1(d)|/d^{1-\beta}<\infty$ for some
$\beta>0$. Yet \eqref{eq:absoluteprime} gives
\[
 \sum_{p\le Z}\frac{|h_1(p)|}{p}
 \sim\frac{3\sqrt3}{2\pi}\log\log Z.
\]
Thus the hypothesis already fails on the primes. Estimating the
signed complementary sum in \eqref{eq:remainder} in this sparse
range remains open.

\par\medskip
\noindent\begin{minipage}{\linewidth}
\textbf{Data availability.} No external datasets were used.
\end{minipage}\par

\raggedbottom

\end{document}